\ifdefined\pdfoutput
\pdfoutput=1
\fi
\documentclass[11pt,reqno,a4paper]{amsart}
\usepackage[T1]{fontenc}
\usepackage{lmodern}
\usepackage{amsmath,amssymb,booktabs,longtable,array}
\usepackage[margin=25mm]{geometry}
\usepackage[expansion=false]{microtype}
\usepackage[hidelinks,bookmarksnumbered]{hyperref}
\hypersetup{
 pdftitle={Identity bases for five-element unital semirings},
 pdfauthor={Aifa Wang},
 pdfsubject={Finite identity bases of finite unital semirings},
 pdfkeywords={finite semirings, identity bases, semiring varieties}
}
\newtheorem{thm}{Theorem}[section]
\newtheorem{lem}[thm]{Lemma}
\newtheorem{prop}[thm]{Proposition}
\newtheorem{cor}[thm]{Corollary}
\theoremstyle{definition}

\newcommand{\supp}{\operatorname{supp}}
\newcommand{\Var}{\operatorname{Var}}
\newcommand{\F}{\mathbb F}
\newcommand{\B}{\mathbb B}
\newcommand{\U}[2]{U_{#1,#2}}

\numberwithin{equation}{section}
\title[Identity bases for five-element unital semirings]{Identity bases for five-element unital semirings}
\author{Aifa Wang, Lili Wang and Haohua Wang}
\date{}
\begin{document}
\begin{abstract}
Of the 295 five-element unital semirings up to isomorphism, 259 have a finite identity basis and 36 are nonfinitely based. The known classification for idempotent addition accounts for 149 types. Exactly five of the other 146 are nonfinitely based. Four have a nonfinitely based image under \(x\mapsto60x\). The fifth is obtained by adjoining a zero to the finitely based four-element semiring \(A_{1465}\). Its three-element additively idempotent image is finitely based. For every \(n\ge5\), the cycle of length \(n\) gives an identity of this extension. Every deduction of that identity from valid identities uses an axiom with at least \(\lceil n/2\rceil\) distinct variables. We also prove that a finite unital semiring with absorbing zero has a finite identity basis if and only if its reduct to addition and multiplication has one.
\end{abstract}
\maketitle
\raggedbottom

\section{Introduction}\label{sec:intro}
A unital semiring has a commutative additive monoid \((A,+,0)\) and a multiplicative monoid \((A,\cdot,1)\). Multiplication distributes over addition on both sides, and \(0x=x0=0\). Multiplication may be noncommutative. We count semirings up to isomorphism, so a semiring and its opposite can represent two different types.

An algebra is \emph{finitely based} (FB) if a finite set of its identities entails all its identities in equational logic. Otherwise it is \emph{nonfinitely based} (NFB). We write \(\Var(A)\) for the variety defined by the identities of \(A\). The notation \(\U n j\) refers to the \(j\)th unital semiring of order \(n\) in Appendix~\ref{app:tables}. A three-digit index alone refers to order five. We reserve \(A_i\) for the four-element representatives of Wang, Wang, Yin and Wu \cite[Table~18]{Four}.

\begin{thm}\label{th:main}
The numbers of finitely based and nonfinitely based unital semirings, up to isomorphism, are given below. Each semiring has the same basis status in the signatures \((+,\cdot,0,1)\) and \((+,\cdot)\).
\[
\begin{array}{c|rr|r}
 |A| & \text{finitely based}&\text{nonfinitely based}&\text{total}\\ \hline
 2&2&0&2\\3&6&0&6\\4&38&2&40\\5&259&36&295\\ \hline
 &305&38&343
\end{array}
\]
At order five the additively idempotent part has \(118\) finitely based and \(31\) nonfinitely based types. The corresponding counts for nonidempotent addition are \(141\) and \(5\).
\end{thm}

Edwards, Mitchell and Ragavan give the totals in the last column and count the additively idempotent types at the four orders as \(1,3,20,149\) \cite[Tables~1 and~3, column \emph{with \(0+1\)} under \emph{up to isomorphism}]{EMR}. The basis status of the 149 five-element types with idempotent addition is known in the binary language \cite[Theorem~1.1 and Appendix~A]{Wang}. At order four the classification of all 2341 semirings with commutative addition already determines the status of all 40 unital types. Its two nonfinitely based unital entries are \(A_{1890}\cong\U4{019}\) and \(A_{1892}\cong\U4{022}\) \cite[Theorem~1.1 and Table~18]{Four}. Proposition~\ref{pr:constants} transfers these results to the language with named zero and one.

Among the 146 five-element types with nonidempotent addition, four of the five negative cases map onto one of these two four-element algebras by \(x\mapsto60x\), where \(60x\) denotes an additive multiple. The fifth, \(\U5{260}\), has a finitely based three-element image. Its four nonzero elements form a binary subalgebra isomorphic to the finitely based \(A_{1465}\). To see why adjoining zero changes the basis status, consider the sum of the edge monomials of a cycle. It absorbs the product of all the vertices, since every vertex occurs twice. Removing any edge destroys the absorption. Theorem~\ref{th:cycle} uses this fact to bound the number of variables needed in a deduction.

For the positive cases, setting the letters of a set \(S\) to one and the other letters to zero counts word occurrences supported in \(S\). The count lies in the additive monoid generated by \(1\). Theorem~\ref{th:lattice} gives a finite-basis criterion for finite commutative unital semirings whose additively idempotent image is a distributive lattice. It applies to 77 entries of the catalogue. Other cases require the multiplicity or position of a particular letter. Section~\ref{sec:completion} specifies which five-element types also follow from existing criteria or from a four-element generator of the same variety.

\section{The signature and the additively idempotent image}\label{sec:idem}
Write terms as polynomials by distributivity. A polynomial is a finite multiset of words in the free monoid on the variables. The empty word represents \(1\), and the empty sum represents \(0\). The support \(\supp(w)\) is the set of letters of \(w\). A letter is \emph{simple} in \(w\) if it occurs exactly once. Until a law permits a further reduction, words retain their order and polynomial sums retain their multiplicities.

Naming the absorbing zero of a finitely based semigroup preserves finite basability \cite[Lemma~4.15]{Four}. For finite unital semirings one can name both constants and also recover a binary basis from a unital one.

\begin{prop}\label{pr:constants}
Let \(A\) be a finite unital semiring with absorbing zero. Its binary reduct is finitely based if and only if \((A,+,\cdot,0,1)\) is finitely based.
\end{prop}
\begin{proof}
Suppose the binary reduct has a finite basis \(\Sigma\). Choose \(M\ge1\) so that \(a^M\) is idempotent for every \(a\in A\). For a multiplicative idempotent \(e\), its centralizer is a unital subsemiring. On it the map \(u\mapsto eu\) preserves sums and products and sends \(1\) to \(e\). Each \(eae\) commutes with \(e\) and is fixed by the map. Hence the corner \((eAe,+,\cdot,0,e)\) is a homomorphic image of the centralizer and satisfies every unital identity of \(A\).

Let \(P=Q\) be a unital identity in polynomial form. Introduce a fresh variable \(z\). Replace each variable \(x\) by \(z^Mxz^M\) and each empty word by \(z^M\). At any evaluation these substitutions take values in the corner with \(e=z^M\), so the translated equation is a binary identity whenever both sums are nonempty. Derive it from \(\Sigma\) and put \(z=1\). If no positive multiple of \(1\) is zero, evaluation at one excludes equality of an empty sum with a nonempty sum. If \(j1=0\) for some \(j>0\), use \(jz^M\) for the empty sum. The valid binary identity \(jx+y=y\) gives \(j1=0\) upon putting \(x=1,y=0\). In all cases \(\Sigma\) and the unital semiring axioms prove the original equation.

Conversely, let \(\Gamma\) be a finite unital basis. Use the binary associative and distributive laws and commutativity of addition throughout. The scalar subsemiring \(\langle 0,1\rangle\) is finite. Choose \(k,d>0\) such that the positive multiples of \(1\) are periodic of period \(d\) from their least positive periodic index \(k\) onward. Include \(kx=(k+d)x\), so that coefficients on a nonempty word may be reduced to representatives.

Write each identity of \(\Gamma\) in polynomial form. For its \(\ell\)th variable choose either \(c_\ell\) or \(c_\ell+X_\ell\), where the \(X_\ell\) are distinct fresh variables and \(c_\ell\) runs through the finite scalar subsemiring, including zero. For each of the two exterior factors choose either \(1\) or a further fresh variable. Multiply the equation by these factors on the left and right, respectively, and distribute. This gives a finite list of equations.

Assume first that \(j1\ne0\) for every \(j>0\). Retain each equation whose two sides are nonempty sums of positive-degree words. To see that these suffice, take a unital deduction between binary terms and expand each stage. Evaluation at zero excludes constant monomials at every stage, and evaluation at one excludes an empty polynomial. After expanding a context with one distinguished occurrence, an axiom step changes copies of the form
\[
                   L\,\sigma(f)\,R \quad\longleftrightarrow\quad
                   L\,\sigma(g)\,R .
\]
Here \(f=g\) belongs to \(\Gamma\), the exterior words \(L,R\) may be empty, and the other summands of the context are fixed. Split each substituted polynomial into its scalar and positive-degree parts. A surviving copy is an instance of one of the retained equations after reducing its coefficients. If a copy is empty on one side, evaluation at one shows that it is empty on the other. Applying the binary equations one copy at a time simulates the step.

If some positive multiple of \(1\) is zero, let \(j\) be the least one. Then \(jx=(j1)x=0\), so \(A\) is a ring of characteristic \(j\). Reduce coefficients modulo \(j\), and represent a zero positive-degree polynomial by \(jy\), using \(jx=jy\) and \(x+jy=x\). In a copy with an exterior factor every scalar term has positive degree after multiplication. Without exterior factors the two scalar terms agree by evaluation at zero. Delete their common value from both sides of the template, which is valid by additive cancellation in \(A\), and retain the resulting binary equation. In the deduction the operation of discarding the scalar term is additive. Thus applying these finitely many equations to the individual copies proves equality of the positive-degree parts at each step. At the two binary endpoints these are the original polynomials.
\end{proof}

For a finite semiring choose \(K\) greater than every additive index and divisible by every additive period. For \(2\le |A|\le5\) we take \(K=\operatorname{lcm}(1,2,3,4,5)=60\). Write \(h(x)=Kx\) for the \(K\)-fold sum of \(x\). Periodicity gives \(2Kx=Kx\) and \(K^2x=Kx\), and distributivity gives
\[
 h(x+y)=h(x)+h(y),\qquad h(x)h(y)=K^2(xy)=h(xy).
\]
Every additively idempotent \(f\) satisfies \(Kf=f\). Thus \(E=h(A)\) consists precisely of the additively idempotent elements. The inclusion \(E\subseteq A\) preserves the binary operations, and \(h\) fixes \(E\) pointwise. The term-retraction theorem applies in the binary language \cite[Theorem~2.4 and Proposition~11.1]{Four}. In the unital language \(h:A\to E\) sends \(1\) to \(e=h(1)\), the unit of \(E\). For \(b,c\in E\) write \(b\le c\) if \(b+c=c\).

\begin{lem}\label{le:image}
In the unital language,
\[
  \Var(E)=\Var(A)\cap\operatorname{Mod}(x+x=x).
\]
Consequently, a finite basis for \(A\), together with \(x+x=x\), is a basis for \(E\). If \(E\) is finitely based, finitely many identities of \(A\) deduce the projection of every identity of \(E\).
\end{lem}
\begin{proof}
The map \(h\) is onto, and \(E\) satisfies \(x+x=x\). This proves one inclusion. If \(E\models s=t\), then \(A\models h(s)=h(t)\). In any additively idempotent member of \(\Var(A)\) we have \(h(u)=u\), so \(s=t\) there. This gives the reverse inclusion.

For the last assertion write \(s^h\) for the term obtained from \(s\) by replacing \(x,0,1\) by \(h(x),0,e\), respectively. The displayed homomorphism identities give \(s^h=h(s)\) by induction on \(s\). Translate a finite basis of \(E\) in this way and include the homomorphism identities and \(h(h(x))=h(x)\). A substitution \(x\mapsto v\) in a proof on \(E\) is simulated by putting \(x=v\) in the translated equation, since \(h(v)=v^h\). Applying this to each proof step derives \(s^h=t^h\).
\end{proof}

\paragraph{Adjoining a zero in the additively idempotent case.}
A nontrivial unital semiring \(B\) with idempotent addition contains the Boolean semiring \(\B=\{0,1\}\). In \(B\times\B\) take the subsemiring
\[
             B^+=(B\times\{1\})\cup\{(0,0)\}.
\]
The element \((0,0)\) is a new zero. The operations on \(B\times\{1\}\) agree with those of \(B\). Since \(\B\) is a subalgebra of \(B\), the construction embeds \(B^+\) in \(B^2\), and projection on the first coordinate maps \(B^+\) onto \(B\). Hence \(B\) and \(B^+\) generate the same binary variety. Iteration reaches order five. The numbering of the resulting algebras is defined in \cite[\S22]{Wang}. Its Appendix~A lists the nonfinitely based indices, and Appendix~C assigns each index to its proof. The last column of our Appendix~\ref{app:tables} specifies the relabellings. Proposition~\ref{pr:constants} transfers the result to the unital language.

\paragraph{Four nonidempotent algebras with a nonfinitely based image.}
Let \(S_7=\{1,a,t\}\), where \(1\) is the multiplicative identity, \(t\) is multiplicatively absorbing, and \(a^2=t\). Addition is idempotent, with the sum of distinct elements equal to \(t\). Every finite additively idempotent semiring whose binary variety contains \(S_7\) is nonfinitely based \cite[Theorem~1.1]{Strong}.

The two four-element negative cases have elements \(0,1,a,t\) and the same multiplication as \(S_7\) on their nonzero elements. In \(\U4{019}\) we have \(1+a=t\), and the nonzero elements form a binary copy of \(S_7\). In \(\U4{022}\) we have \(1+a=a\). In its square the binary subalgebra generated by \(u=(1,1)\) and \(v=(a,0)\) consists of \(u,v\) and the three elements
\[
                      I=\{(a,1),(t,0),(t,1)\}.
\]
Indeed these are \(u+v,\ v^2,\ u+v^2\). The two operations with an element of \(I\) stay in \(I\), as follows from the two coordinate tables. Collapsing \(I\) to \(t\) leaves \(u\) as the multiplicative unit, sends \(v^2\) and \(u+v\) to \(t\), and keeps \(u+u=u,\ v+v=v\). Thus the quotient is \(S_7\). This proves both four-element cases in the binary signature, hence also in the unital signature by Proposition~\ref{pr:constants}.

The images of \(\U5{170}\) and \(\U5{257}\) are isomorphic to \(\U4{019}\), and those of \(\U5{173}\) and \(\U5{261}\) are isomorphic to \(\U4{022}\). In all four cases \(E=\{0,2,3,4\}\), and this order of labels corresponds to \(0,1,2,3\) in the four-element table. Relabelling these last four elements by \(2,1,0,3\) gives, respectively, \(A_{1890}\) and \(A_{1892}\) in \cite[Table~18]{Four}. A finite basis for any of the four five-element semirings would give one for its image by Lemma~\ref{le:image}.

\section{Adjoining a zero to \texorpdfstring{\(A_{1465}\)}{A1465}}\label{sec:cycle}
Write \(A=\U5{260}=\{0,1,e,t,a\}\), with \(e=1+1\). The two operations are
\[
\begin{array}{c|ccccc@{\qquad}c|ccccc}
 +&0&1&e&t&a&\cdot&0&1&e&t&a\\\hline
0&0&1&e&t&a&0&0&0&0&0&0\\
1&1&e&e&t&a&1&0&1&e&t&a\\
e&e&e&e&t&a&e&0&e&e&t&t\\
t&t&t&t&t&t&t&0&t&t&t&t\\
a&a&a&a&t&t&a&0&a&t&t&t
\end{array}
\]
The four nonzero elements form a subalgebra in the binary language. Its multiplicative unit is \(1\), and none of its elements is an additive identity, since \(1+x\ne1\) for each of them. Relabel \(t,1,e,a\) by \(0,1,2,3\), respectively. The restricted tables then have rows
\[
\begin{array}{c@{\qquad}cccc}
 +     &0000&0223&0223&0330\\
 \cdot &0000&0123&0220&0300
\end{array}\,.
\]
Reading each consecutive pair of labels \(i,j\) as the hexadecimal digit \(4i+j\) gives \(\mathtt{002B2B3C}\) and \(\mathtt{001B2830}\). These are the two codes for the finitely based semiring \(A_{1465}\) in \cite[\S8.3 and Table~18]{Four}. Thus \(A\) is obtained from \(A_{1465}\) by adjoining an additive identity that absorbs multiplication. Zhao and Wu studied this operation for commutative flat semirings with idempotent addition \cite{Zero}. Here \(1+1=e\ne1\).

For a word \(w\), let \(S=\supp(w)\) and let \(P[S]\) consist of the occurrences in \(P\) whose support is contained in \(S\). Put
\[
          d_x(P[S])=\sum_{v\in P[S]}|v|_x ,
\]
where \(|v|_x\) is the multiplicity of \(x\) in \(v\). We say that \(P\) \emph{absorbs} \(w\) if \(P+w=P\) is an identity.

\begin{lem}\label{le:chainimage}
The image \(E=60A=\{0,e,t\}\), with unit \(e\), has the following basis relative to the unital semiring axioms.
\[
 x+x=x,\qquad xy=yx,\qquad x^2=x,\qquad x+y+xy=x+y .
\]
In \(E\), a polynomial \(P\) absorbs \(w\) if and only if \(P[S]\) is nonempty and
\[
                    \bigcup_{v\in P[S]}\supp(v)=S .
\]
\end{lem}
\begin{proof}
The addition table gives \(h(0)=0\), \(h(1)=h(e)=e\) and \(h(a)=h(t)=t\). On this image addition is maximum in the chain \(0<e<t\). On \(\{e,t\}\) multiplication is also maximum, and zero absorbs products. This is \(\U3{003}\) in the order \(0,e,t\). The four identities follow from these operations.

Assign zero outside \(S\) and \(e\) on \(S\). Then \(w=e\), and only the words of \(P[S]\) survive. At least one must survive for \(P+w=P\). If a letter of \(S\) occurs in none of these words, change its value to \(t\). Now \(w=t\) and \(P=e\), a contradiction.

Conversely, list the occurrences in \(P[S]\) as \(v_1,\ldots,v_r\), where \(r\ge1\). We claim that \(P\) absorbs \(v_1\cdots v_j\) for \(1\le j\le r\). It absorbs \(v_1\) by additive idempotence. If it absorbs the partial product \(u\), then \(P=P+u+v_{j+1}\), since \(v_{j+1}\) is an original summand. Applying \(x+y=x+y+xy\) to \(u+v_{j+1}\) gives \(P=P+uv_{j+1}\). The full product has support \(S\), so commutativity and multiplicative idempotence identify it with \(w\). For \(S=\varnothing\) the condition requires an actual constant word \(1\) in \(P\). An empty polynomial absorbs no word.

If \(P=Q\) holds in \(E\), additive idempotence implies that each summand of \(Q\) is absorbed by \(P\), and conversely. The deductions just given prove \(P=P+Q=Q\), including the case of empty sums.
\end{proof}

\begin{lem}\label{le:cycleabs}
In \(\U5{260}\), a polynomial \(P\) absorbs \(w\) if and only if
\[
        |P[S]|\ge2\qquad\text{and}\qquad
        d_x(P[S])\ge2\quad\text{for every }x\in S.
\]
\end{lem}
\begin{proof}
Set the letters outside \(S\) to zero and the letters of \(S\) to one. Then \(w=1\), and \(P\) takes the value \(0,1\), or \(e\) according as \(P[S]\) has zero, one, or at least two occurrences. Only \(e\) absorbs \(1\). Now give a single \(x\in S\) the value \(a\). The value of \(w\) is \(a\) or \(t\). If \(d_x=0\), the sum on the right is still a scalar. If \(d_x=1\), it contains one \(a\) and otherwise only ones, so is \(a\). In either case adding \(w\) changes the sum, since \(a+a=t\).

Conversely, if a letter of \(S\) takes zero, then \(w=0\). Suppose all are nonzero. When all take \(1\) or \(e\), the two contained occurrences give a sum \(e\), which absorbs \(w\). A letter assigned \(t\) occurs in a contained word of value \(t\). If some letter is assigned \(a\), the two occurrences of that letter either give a summand \(t\) or give \(a\) in two different summands, whose sum is \(t\). Thus \(P[S]\) absorbs \(w\) in every case, and adding the remaining terms preserves the equality. For \(S=\varnothing\) the first case applies with \(w=1\).
\end{proof}

Wang, Ju and Wang used odd cycles with an anchor term \(x_1z\) to obtain a lower bound of \(n+1\) variables for a family of identities in a variety of additively idempotent semirings \cite[Lemma~6.1 and Proposition~6.2]{Anchored}. For \(A\), Lemma~\ref{le:cycleabs} gives an identity on the vertices of the cycle alone, for both even and odd \(n\).

Let \(C_n\) be the cycle on \(x_1,\ldots,x_n\), where \(n\ge5\), and use cyclic subscripts. For \(D\subseteq E(C_n)\) write \(P_D=\sum_{\{x,y\}\in D}xy\). Set
\[
               P_n=P_{E(C_n)},\qquad W_n=x_1\cdots x_n .
\]
Every vertex occurs in two edge terms, so \(P_n+W_n=P_n\) by Lemma~\ref{le:cycleabs}.

\begin{lem}\label{le:cycleclass}
If \(D\) is a proper subset of the cycle edges, \(P_D\) is its only polynomial representative on \(A\), up to reordering sums and products. The representatives of \(P_n\) are exactly \(P_n\) with any number of additional words, each of support \(\{x_1,\ldots,x_n\}\).
\end{lem}
\begin{proof}
Let \(R=P_D\) hold on \(A\). Assign one on a set of at most two letters and zero elsewhere. On the empty set and on singletons \(P_D\) vanishes, ruling out constants and singleton terms of \(R\). On a two-element set it equals one precisely for an edge of \(D\), and is zero otherwise. Hence each edge \(\{x,y\}\) supplies exactly one word of \(R\) supported on that pair. On this restriction put \(x=a,y=1\). The edge has value \(a\) and \(a^j=t\) for \(j\ge2\), so \(x\) occurs once. Interchanging \(x,y\) proves that the word is \(xy\).

It follows that \(R=P_D+V\) as a formal sum. On \(A\) the additive preorder \(b\preceq c\) given by \(b+d=c\) is the chain \(0,1,e,a,t\). For any summand \(u\) of \(V\) and every assignment,
\[
               P_D\preceq P_D+u\preceq P_D+V=P_D .
\]
Thus \(P_D\) absorbs \(u\) separately. By Lemma~\ref{le:cycleabs}, the edges of \(D\) contained in \(\supp(u)\) include at least two edges and give degree at least two to every letter of \(\supp(u)\). This excludes any letter outside the cycle. Starting at either end of one of these edges forces the other incident edge at that vertex and then the next edge around \(C_n\). It follows that all cycle edges belong to \(D\) and \(u\) has full support. Conversely, \(P_n\) absorbs each full-support word by the same lemma, hence also any sum of them.
\end{proof}

\begin{thm}\label{th:cycle}
For \(n\ge5\), every deduction of \(P_n+W_n=P_n\) from identities valid in the unital algebra \(\U5{260}\) uses an axiom containing at least \(\lceil n/2\rceil\) distinct variables. In particular, \(\U5{260}\) is nonfinitely based in both signatures.
\end{thm}
\begin{proof}
Fix \(k\) with \(2k<n\). Suppose \(P_n+W_n=P_n\) follows from identities in at most \(k\) variables. Read a deduction from \(P_n\) to \(P_n+W_n\) and expand its terms in the commutative polynomial semiring over \(\mathbb N\). Every intermediate polynomial represents \(P_n\) on \(A\). By Lemma~\ref{le:cycleclass}, the polynomial immediately before the first appearance of a word of full support is exactly \(P_n\).

Write \(f=g\) for the axiom used at that step, oriented in the direction of the replacement, and \(\sigma\) for its polynomial substitution. Distributing its one-hole context gives a fixed sum and copies \(C\sigma(f)\) which become \(C\sigma(g)\), with \(C\) a monomial for each copy. Choose a copy producing a full-support word. Its old terms are a submultiset of \(P_n\), hence give \(P_D\) for some \(D\). Since \(C\sigma(f)=C\sigma(g)\) holds on \(A\), Lemma~\ref{le:cycleclass} forces \(D=E(C_n)\). The only common divisor of the \(n\) edge monomials is \(1\). We have therefore found a substitution with
\[
      \sigma(f)=P_n \text{ as a formal sum},\qquad
      \sigma(g) \text{ containing a full-support word}.
\]

Set source variables with zero image to zero and expand \(f,g\) again. Each remaining variable on the left has an image homogeneous of degree \(0,1\) or \(2\). Indeed fix all choices in an expanded monomial except the chosen term at one occurrence of that variable. Every resulting term in \(\sigma(f)\) has degree two. A degree-zero image must be a single empty word, as a second copy would duplicate an edge. Set these variables to one in the axiom. A variable occurring only on the right of the specialized equation cannot occur, since giving it \(t\) and all others one makes the right side \(t\), whereas the left side is a scalar.

A variable with image of degree two occurs just once on the left, as a one-letter word. A second occurrence would duplicate an edge, and a positive-degree factor alongside it would raise the degree above two. Each other left word is a pair of distinct variables with images of degree one. A repeated variable in a pair would produce a square by choosing the same image term twice. A repeated pair would duplicate an edge. To bound the image of a degree-one variable, fix an image letter of its partner in any one pair. Every choice for the first variable must be a neighbour of that fixed vertex in \(C_n\). There are only two choices.

The supports of the specialized left words now form an antichain of singletons and pairs. Assigning one on a singleton or pair in this antichain and zero elsewhere forces exactly one word on the same support on the right. Proper subsets give no terms, as is seen by the same assignments. Assigning \(a\) to one letter at a time again forces exponent one. The right side thus contains every left word, and by antisymmetry of \(\preceq\) the left side absorbs each extra word. An extra word containing a degree-two variable would have to be absorbed even though that variable occurs only once in the entire left polynomial, contrary to Lemma~\ref{le:cycleabs}. Hence all its letters have degree-one images. Their combined images involve at most \(2k\) cycle vertices, even if an axiom variable is repeated many times. The retained left words produce only edges, so no word in \(\sigma(g)\) can have full support. This contradicts the choice of the step.

Taking \(n>2k\) for the largest number \(k\) of variables in a proposed finite unital basis proves nonfinite basability. Proposition~\ref{pr:constants} gives the result in the binary signature as well. Thus adjoining a zero to \(A_{1465}\) changes its basis status even when both algebras are considered in the binary language.
\end{proof}

Wang and Wang determined the basis status of the variety generated by all semirings of each fixed order in the binary language \cite[Theorem~1.1]{FixedOrder}. The following result concerns the subfamily with an absorbing zero and a multiplicative unit. For this subfamily the projection onto the additively idempotent image suffices.

\begin{cor}
The variety generated by all unital semirings of order five is nonfinitely based. The same holds for all unital semirings of order four and for all unital semirings of orders two through five.
\end{cor}
\begin{proof}
Let \(D\) be the direct product of one representative of every type in the specified class. Its identities are exactly those common to its factors. The map \(h(x)=60x\) acts coordinatewise, so \(h(D)\) is the product of their idempotent images. At order four this product projects onto \(\U4{019}\), and at order five onto \(h(\U5{170})\cong\U4{019}\). The product over all four orders has the same quotient. The binary variety of \(h(D)\) therefore contains \(S_7\). Since \(h(D)\) is finite and additively idempotent, \cite[Theorem~1.1]{Strong} makes it nonfinitely based. Proposition~\ref{pr:constants} gives the same conclusion in the unital language. A finite basis for \(D\) would now give one for \(h(D)\) by Lemma~\ref{le:image}.
\end{proof}

\section{Word supports and bounded deductions}\label{sec:words}
For a polynomial \(P\), write \(c_P(S)=|P[S]|\), and let \(P_S\) be the sum of the occurrences with support \emph{equal} to \(S\). All these counts include multiplicities. Let \(i,p\) be the index and period of \(0,1,2\cdot1,\ldots\) in the additive monoid. Two nonnegative integers represent the same scalar if they are equal, or if both are at least \(i\) and are congruent modulo \(p\).

Suppose \(A\models P=Q\). Assign one on \(S\) and zero elsewhere. The surviving terms all have value one, including the empty word, so \(c_P(S)\cdot1=c_Q(S)\cdot1\). Consequently
\begin{align}
 \min(i,c_P(S))&=\min(i,c_Q(S)),\label{eq:count}\\
 |P_S|&\equiv |Q_S|\pmod p .\label{eq:parity}
\end{align}
For \eqref{eq:parity}, note that \(c_P(S)=\sum_{T\subseteq S}|P_T|\), and similarly for \(Q\). Subtract the congruences on proper subsets by induction. The same argument gives exact equality \(|P_T|=|Q_T|\) for every \(T\subseteq S\) whenever \(c_P(S)<i\).

\begin{lem}\label{le:slots}
Fix a finite semiring with commutative multiplication and an integer \(b\). Its valid identities having at most \(b\) word occurrences on each side follow from a finite subset of its identities, together with the unital semiring axioms.
\end{lem}
\begin{proof}
Choose \(m,d\ge1\) with \(x^{m+d}=x^m\) in the finite multiplicative monoid of \(A\). Use commutativity and this identity to reduce all exponents to \(0,\ldots,m+d-1\). List the word occurrences on both sides, with a separate position for each copy. If there are \(r\le2b\) positions, a letter \(x\) has an exponent vector in \(\{0,\ldots,m+d-1\}^r\). Partition the letters by these vectors. Keeping one letter from each class and assigning \(1\) to all others gives a valid equation on at most \((m+d)^{2b}\) letters. There are only finitely many such reduced equations up to renaming. Conversely, substitute the product of all letters of a class for its retained letter. In each position this restores every exponent of that class, and it preserves the original number of word occurrences. These substitutions recover the given equation.
\end{proof}

Call an occurrence of \(P\) with support \(S\) \emph{small} if \(c_P(S)<i\). By \eqref{eq:count} the small supports are the same on both sides, and they form a down-set. With commutative multiplication, process these supports in increasing order of inclusion. At \(S\), the proper-support part \(D\) has already been made identical on both sides. Setting outsiders to zero gives \(D+P_S=D+Q_S\). The exact equality of counts on smaller supports shows that these two sums still have fewer than \(i\) occurrences. Apply Lemma~\ref{le:slots} to replace this restriction inside the full polynomial. For noncommutative multiplication we only need \(i=2\). A nonempty small restriction then consists of one word on each side, of the same support, and its replacement uses the word identities of the corresponding monoid. For \(i=1\) there are no small occurrences.

\begin{lem}\label{le:occ}
Suppose \(p=1\). Assume the small restrictions can be aligned from a finite list. Suppose that each nonsmall original occurrence \(w\) of a polynomial \(Q\) satisfies \(Q+h(w)=Q\). If a finite list deduces all valid absorptions \(P+h(w)=P\), then \(A\) is finitely based.
\end{lem}
\begin{proof}
Let \(A\models P=Q\) and first make the small terms agree. For every nonsmall occurrence \(w\) of \(Q\), the equality of the two polynomial functions and \(Q+h(w)=Q\) give \(A\models P+h(w)=P\). The assumed finite list deduces this last equation. As \(p=1\), the scalar identity \((K+1)1=K1\) also gives \(h(w)+w=h(w)\). Thus
\[
                    P+w=P+h(w)+w=P+h(w)=P.
\]
Adjoin the nonsmall occurrences of \(Q\) to \(P\) one at a time, retaining their multiplicities. The reverse construction adjoins those of \(P\) to \(Q\). The resulting polynomials consist of the common small part and both original multisets of nonsmall terms.
\end{proof}

Here is one condition ensuring that an original nonsmall occurrence \(w\) is absorbed after projection. Let \(p=1\). Suppose \(F\) is a multiplicative submonoid such that \(h(ubv)=ubv\) for \(b\notin F\) and \(u,v\in A\). Assume also
\begin{equation}\label{eq:own}
       x_1+\cdots+x_i=h(x_1)+x_2+\cdots+x_i
       \qquad(x_1,\ldots,x_i\in F).
\end{equation}
Choose \(i-1\) further occurrences supported in \(\supp(w)\). If \(w=h(w)\) at an evaluation, its occurrence already absorbs \(h(w)\). Otherwise all letters of \(w\) take values in \(F\), so the \(i-1\) other words do also. Replacing the value of \(w\) by \(h(w)\) in this subsum preserves it by \eqref{eq:own}, and \(h(w)+h(w)=h(w)\). Thus \(Q+h(w)=Q\). The relevant submonoids, in the labels of Appendix~\ref{app:tables}, are
\[
\begin{array}{c|l}
 F &\text{entries}\\\hline
 \{1\}&\U4{029},\U4{034},182,183,186,196,198,199,203,205,206,\\
 & 234,235,238,249,251,252,256,258\\
 \{1,4\}&189\\
 \{1,3\}&223,246\\
 \{1,2,3\}&247,277,288,290\\
 \{1,3,4\}&254
\end{array}
\]
For example, in \(\U4{029}\) every product with a factor in \(\{0,2,3\}\) has value in this set, and doubling fixes each of its elements. The only remaining sum in \eqref{eq:own} is \(1+1=2+1\).

\section{Lattice images and a common ring}\label{sec:lattice}
Kruse proved that every finite ring has a finite identity basis \cite{Kruse}. The corresponding result for its reduct to addition and multiplication appears in \cite[Proposition~2.7]{Four}. In a ring the additively idempotent image consists of zero alone. The next theorem allows this image to be any bounded distributive lattice, subject to an injectivity condition on its additive group fibres. It applies to the 77 entries marked L in Appendix~\ref{app:tables}.
\begin{thm}\label{th:lattice}
Let \(A\) be a finite commutative unital semiring. Choose a positive integer \(K\) beyond all additive indices and divisible by all additive periods. Put \(h(x)=Kx\), \(E=h(A)\), and \(u=h(1)\). Suppose that \(E\) is a bounded distributive lattice under its semiring operations, with addition as join and multiplication as meet. Suppose also that \(x\mapsto x+u\) is injective on each set
\[
 G_f=\{x\in A:h(x)=f,\ x+f=x\}\qquad(f\in E).
\]
Then \(A\) has a finite identity basis.
\end{thm}
\begin{proof}
We may choose \(K\ge2\). The unit \(u\) of \(E\) is its greatest element, and \(ux=(K1)x=h(x)\le u\). Therefore
\[
 (x+u)+(y+u)=x+y+u,\qquad
 (x+u)(y+u)=xy+h(x)+h(y)+u=xy+u .
\]
The image \(R\) of \(\rho(x)=x+u\) has zero \(u\) and unit \(1+u\). As \(K(x+u)=h(x)+u=u\), its additive monoid is a group, so \(R\) is a commutative ring. Also \(G_f\) is closed under addition, has identity \(f\), and contains the inverse \(f+(K-1)z\) of each \(z\in G_f\).

For a finite support \(S\) put \(f_S=h(\prod_{x\in S}x)\), with \(f_\varnothing=u\). In the lattice \(E\) every word of support \(S\) evaluates to the meet of the values of its letters. Hence its projection is \(f_S\), and \(T\subseteq S\) gives \(f_S\le f_T\). These deductions use only the projected lattice axioms.

Write \(b=K|A|\). Any sum of \(b\) words supported inside \(S\) absorbs \(f_S\). Indeed at any evaluation at least \(K\) of the words have the same value \(a\). Their sum is \(h(a)=f_T\) at that evaluation, where \(T\) is the support of any one of them. Since \(f_T+f_S=f_T\), the entire sum absorbs \(f_S\). The identity adjoining \(f_S\) has at most \(b+K\) word occurrences on a side and follows from Lemma~\ref{le:slots}.

Now let \(A\models P=Q\). Process the supports of the original terms in increasing order under inclusion. At support \(S\), setting the other variables to zero gives \(D+P_S=D+Q_S\), where \(D\) is the common sum on proper subsets already obtained. If both restrictions have fewer than \(b\) terms, use Lemma~\ref{le:slots}. Otherwise the longer side absorbs \(f_S\), by choosing \(b\) of its occurrences. The other side absorbs \(f_S\) as well, by equality of the restrictions. If that side is short, the identity adjoining \(f_S\) has at most \(b+K\) terms and follows from the same lemma. We can therefore use the chain
\[
 D+P_S=D+P_S+f_S=D+Q_S+f_S=D+Q_S
\]
as soon as we have a finite deduction of its middle step. It suffices to prove
\begin{equation}\label{eq:block}
                       f_S+P_S=f_S+Q_S .
\end{equation}

For validity, work first in the quotient \(R\). Put \(P|_T=P(x_i=0\text{ for }x_i\notin T)\). In the polynomial ring with coefficients in \(R\) we have
\[
  \sum_{T\subseteq S}(-1)^{|S\setminus T|}
           \bigl(P|_T-Q|_T\bigr)=P_S-Q_S .
\]
Indeed the coefficient contributed by a word of support \(U\subseteq S\) is \(\sum_{U\subseteq T\subseteq S}(-1)^{|S\setminus T|}\), equal to one for \(U=S\) and zero otherwise. Since \(P=Q\) holds in \(R\), the difference \(P_S-Q_S\) is a zero function there. Under an evaluation in \(A\), put \(f=f_S\) at that evaluation. Each side of \eqref{eq:block} belongs to \(G_f\), even for an empty block, and \(\rho(f)=u\). Their images in \(R\) agree, so injectivity on \(G_f\) proves \eqref{eq:block}. It remains to show that finitely many equations deduce these block identities for all \(S\).

Work over \(\mathbb Z/K\mathbb Z\) in variables \(x_1,x_2,\ldots\). Consider all polynomials vanishing on \(R\) whose monomials have a common support. Order monomials by the exponent at the greatest index where they differ, the larger exponent giving the larger monomial. To see that this is a well-order, observe that the largest index in any descending sequence is bounded by the largest index of its first member. The order on that finite set of coordinates compares them from the last to the first and admits no infinite descent. Multiplication and strictly increasing renamings of the indices preserve the order.

Represent a monomial by its exponent string up to the last occupied index, including internal zeros. Write \(a\preccurlyeq b\) if a subsequence of \(b\) dominates \(a\) coordinate by coordinate. This is the well-quasi-order of Higman's lemma for the alphabet \(\mathbb N\) \cite{Higman}. Here is a proof for this alphabet. Call an infinite sequence bad if no earlier string embeds in a later one. If a bad sequence exists, choose at each place a shortest string still allowing a bad continuation. All chosen strings are nonempty. Write them as \(v_i a_i\), with last exponent \(a_i\). Some subsequence \(a_{i_0},a_{i_1},\ldots\) is nondecreasing, since either a value occurs infinitely often or every tail is unbounded.

Keep the strings before \(i_0\) and follow them by \(v_{i_0},v_{i_1},\ldots\). This sequence has a comparable pair by the minimal choice at \(i_0\). If the first member of the pair is in the initial segment, it also embeds in the corresponding original string. If both are shortened strings, restore their last exponents and match them in order. Either comparison contradicts badness of the original sequence.

An embedding gives a strictly increasing renaming of the positive indices followed by multiplication by a monomial. For each nonzero leading coefficient choose finitely many leading monomials of the vanishing polynomials under consideration such that every leading monomial with that coefficient dominates one of the chosen ones. Otherwise repeatedly choosing an uncovered member would give a bad sequence. Fix one vanishing polynomial for each choice. To reduce an arbitrary such polynomial, rename a chosen relation, multiply by the quotient monomial and subtract it. The leading coefficients agree even if they are zero divisors in \(\mathbb Z/K\mathbb Z\). The other monomials of the multiplied relation have the same support as its leading monomial, since the original relation had that property. The new polynomial still vanishes and its leading monomial strictly decreases. Reduction therefore terminates at zero. The constant monomial corresponds to the empty string.

For each chosen zero polynomial \(g=\sum_\alpha c_\alpha x^\alpha\) of common support \(T\), take \(0\le c_\alpha<K\) and include the identity
\[
                 f_T+\sum_\alpha c_\alpha x^\alpha=f_T .
\]
This lift is valid by the same injectivity argument, with an empty right block. Increasing renamings act on \(f_T\) by renaming its letters. Multiplication by a monomial \(m\) sends \(f_T\) to \(f_{T\cup\supp(m)}\), since \(h(v)m=h(vm)\) and the projected word is a meet. Thus renaming and multiplication in the polynomial reduction give ordinary equational steps at the new support \(S\).

At fixed support \(S\), sums of the form \(f_S+V\), with all words of \(V\) having support \(S\), can be added with identity \(f_S\). Each generator has inverse \(f_S+(K-1)w\) because \(Kw=h(w)=f_S\). Consequently adding or subtracting any of the renamed and multiplied relations is derivable in these sums, using coefficients modulo \(K\). The reduction to zero just proved derives the lift of \(P_S-Q_S\), which is \eqref{eq:block} after adding the terms of \(Q_S\) to both sides. The chain above replaces the \(S\)-block without disturbing any larger support. Induction completes the proof.
\end{proof}
For an L entry, the idempotents \(E\) are the fixed entries on the addition diagonal. With \(a\le b\) given by \(a+b=b\), the product table on \(E\) gives the greatest lower bound of every pair. In each fibre \(Kx=f\), the elements satisfying \(x+f=x\) have distinct entries in column \(u\) of addition. These two table conditions are precisely the lattice and injectivity hypotheses. In the seven ring entries \(E=\{0\}\) and \(\rho\) is the identity.

For example, \(\U5{295}\) has underlying set \(\{0,1,2,3,4\}\), with \(i+j\) and \(ij\) computed in the natural numbers and then truncated at \(4\). The set \(E=\{0,4\}\) is the two-element lattice, and \(G_0=\{0\}\), \(G_4=\{4\}\). The injectivity condition is automatic. In this example \(2^d=4\) for every \(d\ge2\), so it fails every identity \(x^d=x\) required by the Mal'cev product criterion of \cite[Corollary~2.6 and Theorem~4.5]{Malcev}.

\section{Prime periods and multiplicative bands}\label{sec:prime}
\begin{prop}\label{pr:field}
Suppose the additive cyclic monoid of \(1\) has index one and prime period \(p\), \(E\) is finitely based, and \(L\ge1\), \(L\equiv1\pmod{p-1}\), satisfies
\[
 x=px+x^L,\qquad x^{L+p-1}=x^L,\qquad x^Ly^L=y^Lx^L.
\]
Then \(A\) is finitely based.
\end{prop}
\begin{proof}
The scalar identity \((p+1)1=1\) gives \((p+1)x=x\) and \(h(x)=px\). For a polynomial \(P\) put \(H=h(P)\). We may write \(P=P+H\). Take one occurrence \(UxV\) in \(P\), with possibly empty exterior words. As long as \(h(UxV)\le H\), the first displayed identity gives the equational step
\[
 H+UxV=H+U(px)V+Ux^LV
       =H+h(UxV)+Ux^LV=H+Ux^LV .
\]
Initially the inequality holds because the projection of each occurrence is a summand of \(H\). Projecting \(x=px+x^L\) gives \(h(x^L)\le h(x)\). Thus the projection of the occurrence can only decrease at each subsequent replacement, by monotonicity of multiplication in \(E\). Every inequality used in this argument has a deduction from the projected basis.

After the replacements all factors are \(L\)th powers, so the third identity permits their rearrangement. A letter of original multiplicity \(j>0\) now has exponent \(Lj\), which the second identity reduces to
\[
               L+\big((j-1)\bmod(p-1)\big).
\]
An absent letter retains exponent zero. For each resulting word \(v\) we have \(H+pv=H\), so its coefficient may be reduced modulo \(p\). Denote the resulting polynomial by \(N(P)\), using the residues \(0,\ldots,p-1\). We have derived \(P=H+N(P)\).

The scalar subsemiring maps onto \(\F_p\) by \(j1\mapsto j\bmod p\). Hence \(A\models P=Q\) implies that the polynomials define the same function on \(\F_p\). There \(H\) has value zero. The \(p-1\) positive exponents above give the distinct positive exponent classes \(1,\ldots,p-1\), including at an input of zero. After this relabelling, \(N(P)\) and \(N(Q)\) have degree less than \(p\) in each variable. A polynomial with these degree bounds that vanishes on the whole field is zero, by the univariate root bound applied successively to each variable. The coefficients of \(N(P)\) and \(N(Q)\) therefore agree, including the constant coefficient. The lifted basis gives \(h(P)=h(Q)\), which proves \(P=Q\).
\end{proof}
The following values of \(p,L\) satisfy Proposition~\ref{pr:field} for the entries marked F.
\[
\begin{array}{ccl}
p&L&\text{entries}\\\hline
2&1&\U4{028},165,168,172,174,178\\
2&2&\U4{025},153,154,155,156,157,160,164,171\\
2&3&159\\
3&1&265\\
3&3&263 .
\end{array}
\]
For example, in 263 the nonzero scalars have period three from their first term. The tables give \(x=3x+x^3\) and \(x^5=x^3\), and all cubes commute. Its two possible normalized positive exponents are \(3\) and \(4\).

Wang and Wang proved that every subvariety of the variety of multiplicatively idempotent semirings is finitely based in the binary language \cite[Theorem~1.1]{MI}. Proposition~\ref{pr:constants} transfers this conclusion to the unital language for each finite algebra here. Under the extra hypotheses below one can also deduce the required absorption directly from two occurrences in the original polynomial.

\begin{prop}\label{pr:band}
Suppose \(A\) has commutative idempotent multiplication, \(3x=2x\), and \(0,1,2\cdot1\) are distinct. If \(E\) is finitely based, so is \(A\).
\end{prop}
\begin{proof}
By multiplicative commutativity and idempotence a word of support \(S\) is \(m_S=\prod_{x\in S}x\). Here \(h(w)=2w\). If \(P=Q\) holds and \(|P_S|\ne |Q_S|\), each side has at least two occurrences supported in \(S\), by \eqref{eq:count} and exact equality below the threshold two. Suppose \(Q\) contains more copies of \(m_S\). Select two different positions \(a,b\) of \(P[S]\), allowing the words in them to be identical. In the image \(E\), the equality of \(P,Q\) gives \(h(m_S)\le h(P)\). Since \(abm_S=m_S\), multiplying the comparison by \(h(ab)\) gives
\[
                         h(m_S)\le h(abP).
\]

To adjoin \(h(abP)=2abP\) to \(P\), first expand \((a+b)^2=a+b\), obtaining \(a+b=a+b+2ab\). If \(v\) is a third position, expand \((a+b+v)^3=a+b+v\). Its expansion contains \(6abv=2abv\). This summand can be added separately because it is additively idempotent. Indeed, whenever \(D=D+j+R\) and \(j+j=j\), adding \(j\) to the equation gives \(D+j=D\). When \(v\) is either of the two chosen positions, \(abv=ab\) and the square identity suffices. Apply the insertions to all \(v\) with their original multiplicities, retaining \(P\) as a summand. We have derived \(P=P+h(abP)\). By the lifted comparison this sum absorbs \(2m_S\), and \(2m_S+m_S=2m_S\) then gives \(P=P+m_S\). Bring both sides to the maximum of their two multiplicities at each support. This proves finite basability.
\end{proof}

\paragraph{A sum of two nonzero terms.}
For 213,214,219,220 the nonzero elements form a multiplicative monoid \(M\) and any two nonzero elements add to \(t=2\). The image \(E=\{0,t\}\) is Boolean. If the restriction to \(S\) has a unique occurrence, comparison on \(M\) reads its ordinary word function. For 219 the nonzero monoid consists of a unit, a zero \(t\) and two left zeros relative to each other. Its words are determined by the order of first occurrences, using \(x^2=x,\ xyx=xy\). To distinguish two such orders assign two letters the two left zeros and all other letters the unit. A missing letter is detected with the zero of \(M\). For 213, \(M\) has unit, zero \(t\), and letters \(a,b\) with \(a^2=ab=t,\ ba=a,\ b^2=b\). A word is determined by its support, its simple letters (multiplicity one), and, for each simple letter, the set of letters to its right. The word laws
\[
 xyx=yx^2,\qquad x^3=x^2,\qquad x^2y^2=y^2x^2
\]
collect a repeated letter at its last occurrence and sort adjacent squares. The stated data determine the ordered simple letters and the block containing each square. Necessity follows by assigning a tested letter \(a\), a distinct letter \(b\) to test whether it lies to its right, and the remaining letters the unit. The opposite monoids treat 220 and 214, respectively.

In a small restriction the word law on \(M\) is a word law on \(A\) as well, since both words have the same support and vanish together if one of its letters is zero. For any nonsmall word \(w\) required on the other side, \eqref{eq:count} supplies two positions \(a,b\) of \(P[\supp(w)]\). The table gives \(a+b=a+b+2ab\), since \(ab\ne0\) forces two nonzero summands with sum \(t\). In the Boolean image \(2w\le 2ab\) because \(\supp(ab)\subseteq\supp(w)\). Adjoining \(2ab\) therefore lets us adjoin \(2w\) and then \(w\), since \(2w+w=2w\). This aligns the nonsmall terms in all four cases.

\section{Absorbing a projected word}\label{sec:abs}
The following lemma applies when products with sufficiently many factors outside a fixed submonoid vanish after projection to \(E\).

\begin{lem}\label{le:except}
Suppose multiplication is commutative and \(E\) is finitely based. Choose \(\omega\ge1\) with \(a^\omega\) idempotent for every \(a\in A\), and fix \(d\ge0\). Put \(G=\{a:h(a^\omega)=e\}\), where \(e=h(1)\). Assume the following.
\begin{enumerate}
\item \(G\) is a submonoid, \(h(g)=e\) on \(G\), and \(h(x^\omega)=0\) off \(G\).
\item Every product of \(d+1\) elements of \(h(A\setminus G)\) is zero.
\item Let \(D\) be the additive submonoid of \(A^2\) generated by the pairs \((b,bg)\), \(b\in A,\ g\in G\). For \((s,t)\in D\) and \(f\in E\), \(s+f=s\) implies \(t+f=t\).
\end{enumerate}
A single finite set of identities valid in \(A\) deduces every valid absorption \(P+h(w)=P\).
\end{lem}
\begin{proof}
Write \(S=\supp(w)\) and let \(w_T\) retain its letters in \(T\), with their multiplicities. In the projected language one has
\begin{equation}\label{eq:exception}
 h(w)=\sum_{\substack{T\subseteq S\\ |T|\le d}}
           h\left(w_T\prod_{x\in S\setminus T}x^\omega\right).
\end{equation}
Under an evaluation call a letter exceptional if its value lies outside \(G\). A summand missing an exceptional letter from \(T\) vanishes. Each other summand evaluates to \(h(w)\). When there are more than \(d\) exceptional letters, \(h(w)=0\) by (2). Idempotence of addition in \(E\) proves the formula, hence it is deducible from the lifted basis.

Fix \(T\) in \eqref{eq:exception}. Set letters outside \(S\) to zero and letters in \(S\setminus T\) to one. The given identity now says that the resulting sum absorbs \(h(w_T)\). Each original occurrence of \(P[S]\) determines a function \(A^T\to A\) under this specialization. Group occurrences with the same function, with values still taken in \(A\). There are at most \(|A|^{|A|^d}\) classes. From a class of size \(m\) retain \(m'\le i+p-1\) of its positions, choosing \(0\le m'\le m\) and \(m'1=m1\). For every value \(a\), \(m'a=(m'1)a=(m1)a=ma\). Hence the selected positions have exactly the original sum function on \(A^T\).

Restore the selected words in their original form. If a letter of \(S\setminus T\) lies outside \(G\), its \(\omega\)th power makes the corresponding summand in \eqref{eq:exception} zero. Otherwise the selected values \(b_j\) become \(b_jg_j\) with \(g_j\in G\), and the value of that summand is \(h(w_T)\). By addition of generator pairs,
\[
                   \left(\sum_j b_j,\ \sum_j b_jg_j\right)\in D .
\]
The first coordinate absorbs \(h(w_T)\), so the second does also by (3). This proves an identity adjoining the specified summand to the restored words. Either side has at most \((i+p-1)|A|^{|A|^d}+K\) word occurrences, independent of \(S,w,P\). Lemma~\ref{le:slots} thus gives a finite set of identities for all these adjunctions. Add the unselected words back, repeat for each \(T\), and use \eqref{eq:exception} to obtain \(P=P+h(w)\).
\end{proof}

For the following entries take \(\omega=60\). The last column specifies \(D\) completely by listing its off-diagonal pairs, where \(st\) denotes \((s,t)\). The diagonal is always present since \(1\in G\).
\[
\begin{array}{c|c|c|l}
\text{entry}&G& d & D\setminus\{(a,a):a\in A\}\\\hline
150&12&1&03,12,21,30\\
161&12&1&12,21,34,43\\
179&12&1&12,43\\
186,196,238&12&2&12\\
189&124&1&12,14,41,42\\
223&123&1&12,13,31,32\\
266&123&0&04,12,13,23,32,40\\
267,274&123&1&12,13,23,32\\
277,288&123&1&12,13,23
\end{array}
\]
For each row the diagonal and the displayed pairs contain the generators of \(D\) and are closed under addition. For example, in 186 the only nondiagonal generator is \((1,2)\). Adding \((b,b)\) to it gives \((1,2),(2,2),(2,2),(1,2),(1,2)\) as \(b\) runs from 0 to 4, and twice \((1,2)\) is \((2,2)\). The idempotents fixing 1 under addition are \(0,3,4\), all of which fix 2. Outside \(G\) the projected values are \(0,3,4\), with \(3^2=4\) and \(3\cdot4=4^2=0\). This gives \(d=2\). In each remaining row, conditions (2) and (3) are read in the same way from the indicated complement of \(G\) and the two addition rows of each pair. For 186, 189, 196, 223, 238, 277 and 288 the period is one, so \eqref{eq:own} and Lemmas~\ref{le:slots}, \ref{le:occ} and \ref{le:except} prove finite basability.

\paragraph{A three-element image.}\label{par:three}
For 246, 247, 254, 276 and 290 the image is the chain of Lemma~\ref{le:chainimage}. In particular two projected words with the same support agree. Put \(S=\supp(w)\). The identity \(P+h(w)=P\) holds precisely when
\[
 c_P(S)\ge i,\qquad \bigcup_{v\in P[S]}\supp(v)=S.
\]
With one on \(S\) and zero outside, the identity reads \((c_P(S)+K)1=c_P(S)1\). This forces \(c_P(S)\ge i\) by the definition of the scalar index. Projection to \(E\) gives the support condition by Lemma~\ref{le:chainimage}. Conversely, the operations of each of the five semirings give
\[
 \sum_{j=1}^i x_j=\sum_{j=1}^i x_j+h(x_1\cdots x_i),\qquad
 h(x)+y=h(x)+y+h(xy).
\]
Choose \(i\) contained occurrences \(v_1,\ldots,v_i\). The first identity adjoins \(h(v_1\cdots v_i)\). If its support still misses some \(x\in S\), choose an original contained occurrence \(v\) containing \(x\). The second identity adjoins \(h(v_1\cdots v_i v)\) while retaining the earlier terms. Each such step increases the support, so it eventually reaches \(S\). The projected basis then identifies this product with \(h(w)\). Here \(i=2\) for 246, 247, 254 and 276, and \(i=3\) for 290. Lemma~\ref{le:occ} proves finite basability for the period-one cases. The remaining case, 276, has period two.

\paragraph{Products of two distinct occurrences.}
For 205,206,251,252 let \(b(u,v)=uv\), and for 256 let \(b(u,v)=u^2v\). Write \(B\) for the sum of \(h(b(u,v))\) over ordered pairs of different \emph{positions} in \(P[S]\). We claim that \(P+h(w)=P\) holds exactly if \(c_P(S)\ge2\) and \(h(w)\le B\) as an identity on projected terms. The pair law \(x+y=x+y+h(b(x,y))\) gives sufficiency by retaining both positions while inserting all these projections and then using the lifted comparison.

For necessity, the count follows by assigning one on \(S\). Restrict to \(S\) and project. In these images there are no nonzero zero divisors. A zero letter in \(S\) makes the target zero, so take all its letters nonzero. For 256, \(u^2v+v^2u\ge u+v\) for all three nonzero elements of \(E\), as seen by multiplication with its unit and by the two nonunit rows. Thus the pair sum dominates the original projected sum. In 205 and 251 the nonzero elements are the unit \(e\) and two elements \(b,t\) forming a left-zero band, ordered \(b<e<t\) additively. For 206 and 252 reverse all products. If some occurrence takes \(t\), the ordered pairs give \(t\). If all are \(e\) or all are \(b\), their common value is obtained. In the mixed \(e,b\) case the pair sum can be smaller than the original sum only if precisely one position has value \(e\), in which case the pair sum is \(b\). The projected absorption rules out \(t\) for \(w\). A value \(e\) for \(w\) would require every letter of \(S\) to have value \(e\), contrary to the presence of an occurrence of value \(b\). This proves necessity. Small word identities in the four band cases follow from \(x^2=x,\ xyx=xy\), or the reversed laws. Content and the order of first occurrences are separated by zero and the two left zeros. Entry 256 has commutative multiplication. The count reduction and Lemma~\ref{le:occ} finish these five cases.

\section{Simple letters and square-zero elements}\label{sec:markers}
\paragraph{Commutative multiplication.}
Consider \(\U4{029},\U4{034},203,249,258\). All satisfy \(x^3=x^2\). For a word \(w\) of support \(S\) and a simple letter \(y\), put
\[
 q_S=h\left(\prod_{x\in S}x^2\right),\qquad
 g_y=h\left(y\prod_{x\in S\setminus\{y\}}x^2\right).
\]
In the two order-four algebras \(E=\{0,e,b\}\) with \(b^2=0,\ eb=b\). In 203,249 there is also \(t\), with \(b=3,t=4\). In 258 the labels are \(b=4,t=3\). In the image \(b^2=0,\ bt=b,\ t^2=t\). The projected word is the join of \(q_S\) and all \(g_y\). With no \(b\) present all these terms agree, assuming no zero letter. A factor \(b\) survives only as a single occurrence, and two such factors give zero. Thus the decomposition is an identity of \(E\) and follows from its basis for every finite support.

The common count requirement for \(P+h(w)=P\) is \(c_P(S)\ge2\). For the order-five entries the union of supports in \(P[S]\) must also cover \(S\), by assigning a missing letter \(t\), the others one and outsiders zero. The table identities
\[
 x+y=x+y+h((xy)^2),\qquad
 h(x^2)+y=h(x^2)+y+h((xy)^2)
\]
first adjoin the squared projection of two contained occurrences. Applying the second equation successively to the other words of a cover extends their support to \(S\), giving \(q_S\). At order four the squares in \(E\) take values \(0,e\), with multiplication given by meet. The squared projection of the first two contained occurrences already dominates \(q_S\).

For each simple \(y\), either some contained occurrence uses \(y\) exactly once, or there are enough contained occurrences omitting it. The omission thresholds are
\[
\begin{array}{c|ccccc}
 &\U4{029}&\U4{034}&203&249&258\\\hline
 \text{number required}&1&2&1&2&\text{no omission alternative}.
\end{array}
\]
For necessity put \(y=b\), the other letters of \(S\) at one, and outsiders at zero. Repeated \(y\)'s contribute zero. In the absence of a single \(y\), the resulting scalar sum must absorb \(b\), giving exactly the stated thresholds. For sufficiency it remains to insert each \(g_y\) in the presence of \(q_S\). They can differ with \(g_y\ne0\) only if \(y=b\), every other letter is nonzero and none is \(b\). A contained occurrence with exactly one \(y\) then contributes \(b\). Omitting witnesses contribute nonzero scalars, or \(t\) when available. One such value absorbs \(b\) in the threshold-one cases, any sum of two does so in the threshold-two cases. Each insertion uses \(q_S\) and at most two original positions. In all five tables \(h(z)=2z\), so adding \(g_y\) gives at most six word occurrences on either side, regardless of \(|S|\). Lemma~\ref{le:slots} supplies these equations. Since each step retains its witnesses, one original occurrence can serve more than one simple letter. The decomposition of \(h(w)\) and Lemma~\ref{le:occ} now prove finite basability.

\paragraph{The prefix of a simple letter.}
For 182 and 234 the multiplicative monoid has elements \(0,1,e=2,b=3,c=4\), with \(b^2=b,\ c^2=bc=0,\ cb=c\), and \(e\) acts as a unit on \(b,c\). The additive order in \(E\) is \(0<c<b<e\). We will use
\begin{equation}\label{eq:prefixword}
 x^3=x^2,\qquad xyx=x^2y,\qquad x^2y^2=y^2x^2.
\end{equation}
Between its first two occurrences a repeated letter has the form \(xux\). The second law replaces it by \(x^2u\), using \(u=1\) if the occurrences are adjacent. A later \(x\) is removed by \(x^2vx=x(xvx)=x^3v=x^2v\). These steps preserve the order of the first occurrences and leave a square at the first position of each repeated letter. The third law sorts the squares between successive simple letters. Thus the normal word is determined by its support, its simple letters, and, for each simple \(y\), the set of letters preceding \(y\). Conversely assign zero to detect a missing letter. Assign \(y=c\) and the other letters one to distinguish a simple \(y\) from a repeated one. If \(y\) is simple, assign a second letter \(b\) and all others one. The product is zero precisely when that second letter occurs before \(y\). These evaluations distinguish the normal words and prove completeness for the small restrictions.

Let \(B_y\) be the set of letters before a simple \(y\) in \(w\). For \(B\subseteq S\setminus\{y\}\), let \(g(B,y,S)\) be the projection of the product of the squares of \(B\), followed by \(y\), followed by the squares of \(S\setminus(B\cup\{y\})\). The order within either block of squares is immaterial. Also \((uv)^2=u^2v^2\) by \eqref{eq:prefixword}, and any square already present before \(y\) may be repeated after \(y\). Just as in the commutative case,
\[
                    h(w)=q_S+\sum_{y\text{ simple in }w} g(B_y,y,S).
\]
Indeed one occurrence taking \(c\) survives precisely if no preceding factor takes \(b\). A zero or two occurrences taking \(c\) kill the product. This calculation in \(E\) also gives \(g(B',y,S)\le g(B,y,S)\) for \(B\subseteq B'\). Two contained occurrences suffice to adjoin \(q_S\) by \(x+y=x+y+h((xy)^2)\), since the squares in \(E\) multiply as meet on \(0,b,e\). The scalar count proves that two are necessary.

For a simple \(y\) let \(O\) be the multiset of original occurrences in \(P[S]\) omitting \(y\). A word \(v\) is a witness for a set \(B\) if \(y\) occurs once in \(v\) and every letter before that occurrence belongs to \(B\). The condition for adjoining \(g(B_y,y,S)\), once \(q_S\) is present, is as follows.
\[
\begin{array}{c|cc}
 |O|&182&234\\\hline
 0&\text{a witness for }B_y&\text{a witness for }B_y\\
 1,\ O=\{r\}&\text{always}&\text{a witness for }B_y\cup\supp(r)\\
 \ge2&\text{always}&\text{always}
\end{array}
\]
All witnesses in this table must belong to \(P[S]\). For necessity assign \(y=c\), the letters of the indicated preceding set one, the other letters of \(S\) the value \(b\), and outsiders zero. The target contributes \(c\). Among words using \(y\), exactly those satisfying the witness condition contribute \(c\). In the middle row for 234 the lone omission \(r\) has value one and \(1+c\ne1\).

For example, in 234 take \(P=x+xy\) and \(w=yx^2\). Then \(B_y=\varnothing\), but the original word \(xy\) has \(x\) before \(y\). The omission \(r=x\) accounts for this extra letter. When \(x=b,y=c\), the product \(xy\) vanishes and \(x=b\) absorbs \(c\). When \(x=1,y=c\), the omission alone no longer absorbs \(c\), but \(xy=c\). The mixed condition gives \(P+h(yx^2)=P\) in both cases and, by the deduction below, identically.

Write \(v=pyq\) for a word witnessing the prefix condition, with \(p=1\) or \(q=1\) for an empty block. Use the following identities, in which \(z\) will supply letters of \(S\) missing from the witness.
\begin{align}
 F&=h((pyqz)^2),&
 v+F&=v+F+h(p^2yq^2z^2),\label{eq:pref1}\\
 F&=h((yrz)^2),&
 r+F&=r+F+h(yr^2z^2) &&\text{in 182},\label{eq:pref2}\\
 F&=h((yrsz)^2),&
 r+s+F&=r+s+F+h(yr^2s^2z^2) &&\text{in 234}.\label{eq:pref3}
\end{align}
The fourth equation, in 234, is
\begin{gather}
 F=h((yruz)^2),\qquad J=h(u^2r^2yz^2),\qquad T=h(u^2yr^2z^2),\notag\\
 r+F+J=r+F+J+T .\label{eq:pref4}
\end{gather}
For \eqref{eq:pref1}--\eqref{eq:pref3}, an inserted term different from \(F\) and nonzero requires \(y=c\), all the other arguments nonzero and different from \(c\), and no \(b\) in the indicated preceding blocks. In \eqref{eq:pref1} the witness then gives \(c\). In \eqref{eq:pref2} one omitting value from \(\{1,e,b\}\) absorbs \(c\) in 182, and in \eqref{eq:pref3} two do so in 234. In \eqref{eq:pref4} the only additional case is \(T=c,\ J=0\), requiring \(r=b\), which absorbs \(c\). Thus the four equations follow directly from the two tables.

If \(v=pyq\) witnesses the allowed prefix \(B\), choose \(z\) to list the missing letters of \(S\). In \eqref{eq:pref1}, \(F=q_S\), and the term adjoined is \(g(\supp(p),y,S)\) by \eqref{eq:prefixword}. It absorbs \(g(B,y,S)\) because \(\supp(p)\subseteq B\). In the middle row for 234 this gives \(J=g(B_y\cup\supp(r),y,S)\). In \eqref{eq:pref4} choose \(u\) to list \(B_y\) and \(z\) to list the remaining letters outside \(B_y\cup\supp(r)\cup\{y\}\). Then \(F=q_S\) and \(T=g(B_y,y,S)\). The identity adjoins \(T\) using the original summand \(r\) and the \(J\) just obtained. Equations \eqref{eq:pref2} and \eqref{eq:pref3} handle the cases where the omissions alone suffice, by adjoining \(g(\varnothing,y,S)\). This derives every summand in the displayed decomposition of \(h(w)\). Lemma~\ref{le:occ} proves finite basability for 182 and 234. Reversing products gives 183 and 235. The two-sided transfers in Appendix~\ref{app:maps} give 198 and 199 from 183 and 182 respectively.

\section{Parity on individual supports}\label{sec:parity}
Here the scalar period is two. With index one, \(3x=x\) gives \(P+h(P)=P\) and \(2x=h(x)\). For a valid identity \(P=Q\) the projected basis derives \(h(P)=h(Q)\). Thus we may keep a common idempotent summand \(H=h(P)+h(Q)\) which absorbs the projections of every original occurrence. At index two first align the small restrictions. For 266,267,274,276, a nonsmall occurrence \(w\) and a second occurrence \(v\) supported inside \(\supp(w)\) satisfy
\[
 w+v=w+v+h(w).
\]
To evaluate the last identity, let \(U\) be the set of values assigned to the letters of \(w\). Write \(g=\prod_{a\in U}a\) and let \(M\) be the submonoid generated by \(U\), with the empty product included. The value \(s\) of \(w\) lies in \(gM\), since each member of \(U\) occurs at least once. The value \(b\) of \(v\) lies in \(M\). For a fixed \(s\), the following sets list the possible \(b\) as \(U\) varies, including \(U=\varnothing\).
\[
\begin{array}{c|ccccc}
 &s=0&s=1&s=2&s=3&s=4\\\hline
266&01234&1&123&13&0134\\
267,274&01234&1&123&13&01234\\
276&01234&1&123&13&1234
\end{array}
\]
For instance \(s=1\) requires \(U\subseteq\{1\}\), and \(s=3\) allows only \(1,3\) as factors. In each cell \(s+b+h(s)=s+b\) by the addition table. Lemma~\ref{le:slots} therefore deduces the absorption of \(h(w)\) in the polynomial containing \(w\). If \(A\models P=Q\), this absorption is valid in the other polynomial as well. Lemma~\ref{le:except} deduces it there for 266, 267 and 274. For 276 use the three-element image criterion in Section~\ref{sec:abs}. Both polynomials can now be given the same summand \(H\), the sum of the projections of all nonsmall occurrences in either polynomial. In both index cases we have \(2w=h(w)\) and \(H+2w=H\) for each word under consideration. Consequently the sums \(H+V\) of such words form an abelian group of exponent dividing two, with identity \(H\).

\paragraph{Different words with the same support.}
For 169,267,274,276 one has
\begin{equation}\label{eq:same}
 h(u)+h(v)+u=h(u)+h(v)+v\qquad(\supp(u)=\supp(v)).
\end{equation}
Indeed the pairs of values of two such words belong to the multiplicative submonoid of \(A^2\) generated by \((a^j,a^k)\) with \(j,k>0,\ a\in A\), together with \((1,1)\). Commutativity permits taking one such pair for each letter. Besides the diagonal the only possible unordered pairs are \(\{2,4\}\) for 169, \(\{0,4\}\) for 267 and 274, and none for 276. In each case the stated set with the diagonal is closed under pairwise multiplication and contains all the generating powers. Substitution of the one exceptional pair into \eqref{eq:same} verifies the identity. Lemma~\ref{le:slots} gives a finite deduction. With \(H\) present use a single original representative word for each nonsmall support. Its projection is absorbed by \(H\) on both sides. The coefficients for that \emph{exact} support agree modulo two by \eqref{eq:parity}. The small terms were aligned at the start, so this gives the required identity.

In 166 the laws \(x^2=x,\ xyx=xy\) delete all but the first occurrence of each letter. Its image has unit \(e\), zero, and two further elements that form a left-zero band. The table gives
\[
 h(xy)+h(yx)+xy=h(xy)+h(yx)+yx.
\]
Let \(u,v\) contain the same letters, each once. Starting with the order in \(u\), fix the letters in the order prescribed by \(v\), moving the next required letter \(x\) leftward by adjacent transpositions. The fixed prefix already agrees with \(v\), and the letters left after its removal, apart from the moving \(x\), retain their order from \(u\).

For every intermediate word \(q\) we claim \(h(q)\le h(u)+h(v)\). Evaluate in \(E\). A zero letter makes all words zero. Otherwise the first letter with value different from \(e\) determines the product, and a word of units has value \(e\). If the fixed prefix has a nonunit letter, its first one gives the value of \(v\). If the moving \(x\) is the first nonunit, it gives the value of \(v\) as well. In the remaining case the first nonunit is in the residual order of \(u\), and gives its original value. Indeed, moving \(x\) to the left could not put another nonunit ahead of it if \(x\) had originally been the first. This proves the claim pointwise.

For a swap \(q=LxyR,\ q'=LyxR\), multiply the displayed two-letter law by \(L,R\), obtaining \(h(q)+h(q')+q=h(q)+h(q')+q'\). The projected basis and the claim give \(H+h(q)+h(q')=H\), since \(H\) already absorbs \(h(u),h(v)\). Thus \(H+q=H+q'\). Iterating yields \(H+u=H+v\). Equation~\eqref{eq:parity} now finishes the proof for 166 and, by reversal, for 167.

\section{A square-zero component}\label{sec:square}
This section covers \(\U4{024},150,179,266\) directly, and 151,161,162 by explicit homomorphisms in Appendix~\ref{app:maps}. In each direct case \(C\) is the set of nonzero scalars and \(N=A\setminus(C\cup\{0\})\). Multiplication is commutative, \(c^2=c\) for \(c\in C\), \(N^2=0\), and \(CN\subseteq N\cup\{0\}\). Every \(c\in C\) absorbs \(N\) on addition. These assertions follow from their operations. In particular \(x^3=x^2\). For a fixed support \(S\) set
\[
 m_J=\prod_{y\in J}y\prod_{x\in S\setminus J}x^2,\qquad
 m_0=\prod_{x\in S}x^2,\qquad m_y=y\prod_{x\in S\setminus\{y\}}x^2 .
\]
Here \(J\) is the set of simple letters, \(m_0=m_\varnothing\), and \(m_y=m_{\{y\}}\). We suppress the fixed support \(S\) in this notation. The two words \(m_y,m_0\) can differ only when \(y\) takes a value in \(N\) and all other letters of \(S\) take values in \(C\).

\paragraph{Two-torsion in the lower component.}
For \(\U4{024},150,266\) use the common summand \(H\) of Section~\ref{sec:parity}. The index is one for \(\U4{024},150\) and two for 266. Each relevant original occurrence \(m_J\) ensures that \(H\) absorbs \(h(m_0)\) and the projections \(h(m_{J'})\) for all \(J'\subseteq J\). Indeed these projections lie below \(h(m_J)\) in \(E\) because at evaluations with a single nonscalar the smaller simple set can only remove a nonzero contribution, and the cases of zero or several such letters agree. The lifted basis therefore makes these absorptions available. The tables give
\[
 h((xy)^2)+xy=h((xy)^2)+x^2y+xy^2+(xy)^2.
\]
Write \(J=J_1\sqcup J_2\) and substitute \(x=\prod_{z\in J_1}z,\ y=\prod_{z\in J_2}z\). Multiply by \(\prod_{z\in S\setminus J}z^2\). On both sides the projected summand is \(h(m_0)\), since \(h(u)v=h(uv)\) and \(x^3=x^2\). This gives \(m_J=m_{J_1}+m_{J_2}+m_0\) with \(H\) added to both sides. Subtracting \(m_0\) in the group with identity \(H\) is the same as adding \(m_0\), by \(H+2m_0=H\). Thus \(m_J+m_0\) is additive under disjoint union of simple sets. Induction on \(|J|\) gives the ordinary polynomial identity
\begin{equation}\label{eq:coord}
 H+m_J=H+m_0+\sum_{y\in J}(m_y+m_0).
\end{equation}
For \(J=\varnothing\) the sum is empty. Before the parenthesized terms are taken into account, each original occurrence contributes one \(m_0\). At exact support \(S\) the parity of this number agrees on the two sides by \eqref{eq:parity}, after the common small terms have been set aside.

Process nonsmall supports \(S\) in decreasing order of inclusion, expanding their words by \eqref{eq:coord} as they are reached. If there is an original word \(v\) supported in \(S\setminus\{y\}\), it is still available. The identity \(v+m_y=v+m_0\) holds, since wherever the two marked values differ, \(v\) is a nonzero scalar absorbing the lower contribution. Lemma~\ref{le:slots} deduces it uniformly. Use it, with \(H+2m_0=H\), to remove the correction \(m_y+m_0\). Existence of such a \(v\) agrees on both sides by the zero-versus-positive scalar count.

Suppose there is no original occurrence supported inside \(S\setminus\{y\}\). Set \(y=\epsilon\), taking \(\epsilon=3\) for \(\U4{024}\) and 150, and \(\epsilon=4\) for 266. Assign zero outside \(S\). Give each \(z\in S\setminus\{y\}\) a value in \(\{1,2\}\) and put \(\delta_z=1\) for the choice 1 and \(\delta_z=0\) for the choice 2. The rules
\[
              \epsilon+\epsilon=0,\qquad 1\epsilon=\epsilon,\qquad
              2\epsilon=0,\qquad \epsilon^2=0
\]
identify the value of \(P\) in \(\{0,\epsilon\}\) with the following polynomial function over \(\F_2\). If \(a_P(T,y)\) counts original words of exact support \(T\) in which \(y\) occurs once, this function is
\[
        \sum_{y\in T\subseteq S}
                    a_P(T,y)\prod_{z\in T\setminus\{y\}}\delta_z .
\]
Indeed a word using \(y\) at least twice vanishes. Every other surviving word uses \(y\) once and contributes exactly its indicated monomial. Taking the bits to be the indicator of each subset \(V\subseteq S\setminus\{y\}\) reads the sum of the coefficients indexed by \(T\setminus\{y\}\subseteq V\). Subtraction on proper subsets recovers each coefficient, including \(a_P(S,y)\bmod2\). In a valid identity this coefficient agrees with \(a_Q(S,y)\bmod2\). Common small words contribute equally. This accounts for every remaining term \(m_y+m_0\) in \eqref{eq:coord}.

\paragraph{A threshold of two in the lower component.}
In 179 the nonzero lower elements are \(a=4,t=3\). The sum of any two is \(t\), and \(t\) absorbs both. Multiplication by a nonzero scalar leaves a nonzero lower value, with \(1a=a\) and \(2a=t\). First align the small restrictions. At every support \(S\) containing a nonsmall occurrence of exact support \(S\) on either side, both restricted sums have at least two positions by \eqref{eq:count}. If all letters in \(S\) take nonzero scalar values, the two positions contribute a sum \(2\) and absorb \(h(m_0)\). Otherwise \(m_0=0\). Lemma~\ref{le:except} therefore adjoins \(h(m_0)\) on both sides. The multiplication and addition tables give
\[
 h((xy)^2)+xy=h((xy)^2)+x^2y+xy^2 .
\]
With \(h(m_0)\) present, this equation splits \(m_J\) into \(m_{J_1}+m_{J_2}\) whenever \(J=J_1\sqcup J_2\) with both parts nonempty. Use the two products of the letters of \(J_1,J_2\) for \(x,y\), and multiply by the squares of the letters outside \(J\) in \(S\). Induction gives \(\sum_{y\in J}m_y\) for every nonempty \(J\). For \(J=\varnothing\), \(h(m_0)\) absorbs \(m_0\), whose possible values are \(0,1,2\).

Suppose an original occurrence \(v\) has support inside \(S\setminus\{y\}\). If \(v\) was small, retain \(v\) itself. Otherwise retain the all-squared projection already adjoined at \(\supp(v)\). Call this term \(D\). Then
\[
                 D+h(m_0)+m_y=D+h(m_0).
\]
When \(m_y\) takes a nonzero lower value, every letter of \(v\) takes a nonzero scalar value, so \(D\) is a nonzero scalar and absorbs \(m_y\). When \(m_y\) takes a scalar value, \(h(m_0)\) absorbs it. These cases prove the equation, and Lemma~\ref{le:slots} deduces it since its number of occurrences is bounded. The presence of such a \(v\) agrees on the two sides by \eqref{eq:count} on \(S\setminus\{y\}\).

Finally assume that no occurrence omits \(y\) and is supported in \(S\). Assign \(y=a\), the other letters of \(S\) one and outsiders zero. A word supported in \(S\) contributes \(a\) if it has exactly one \(y\), and zero if it has two or more. The values \(0,a,t\) distinguish cumulative counts of zero, one, and at least two. The same holds on every subset of \(S\) containing \(y\). If the count on \(S\) is one, the support of the unique contributing word is the least such subset with nonzero count. Thus unequal residual multiplicities of \(m_y\) at exact support \(S\) are possible only if each side originally had at least two contributing occurrences inside \(S\).

Choose two such positions on each side. Neither could have been removed by an omission on a smaller support, since that omission would also lie in \(S\setminus\{y\}\). Each position is still represented by its small word or by its \(y\)-marked term. Together with \(h(m_0)\) these two positions absorb a further \(m_y\). If \(m_y\) takes a nonzero lower value, both positions also take nonzero lower values, and their sum \(t\) absorbs the third. In the all-scalar case \(h(m_0)\) absorbs it. This uses a bounded number of positions, so Lemma~\ref{le:slots} supplies the deduction. Keep the two original positions and increase the smaller multiplicity to the larger one. Performing this at every remaining pair \((S,y)\) proves finite basability for 179.

\section{Proof of the classification theorem}\label{sec:completion}
\begin{proof}[Proof of Theorem~\ref{th:main}]
For an additively idempotent entry, the permutation in Appendix~\ref{app:tables} identifies its binary reduct, after any adjunctions of a zero in Section~\ref{sec:idem}, with its five-element representative in \cite[\S22 and Appendices~A and~C]{Wang}. At order five the 149 such entries give 118 FB and 31 NFB types. At order four the earlier classification covers all 40 unital entries, including those with nonidempotent addition \cite[Theorem~1.1 and Table~18]{Four}.

The 146 five-element types with nonidempotent addition split as follows. Each row counts only types not already counted above it.
\begin{center}
\begin{tabular}{@{}lrr@{}}
\toprule
Five-element types with nonidempotent addition & FB & NFB\\
\midrule
Multiplicatively idempotent types & 41 & 0\\
The field \(\mathbb F_5\) (entry 291) & 1 & 0\\
Entries 177, 264 and 265 & 3 & 0\\
Types paired with a four-element generator in Appendix~\ref{app:maps} & 19 & 0\\
Remaining entries & 77 & 5\\
\midrule
Total & 141 & 5\\
\bottomrule
\end{tabular}
\end{center}

The multiplication diagonals in Appendix~\ref{app:tables} give the first row, to which \cite[Theorem~1.1]{MI} applies. The two operations of 291 are addition and multiplication modulo five, so its entry follows from the finite ring theorem \cite{Kruse,Four}.

For the third row, fix \(d\ge2\) and put \(m=2^d-2\). The semiring variety defined by
\[
                  x^d=x,\qquad (m+1)x=x,\qquad mx^2=mx
\]
has every subvariety finitely based \cite[Corollary~2.6 and Theorem~4.5]{Malcev}. Take \(d=4\) for 177 and \(d=3\) for 264 and 265. In the label order \(0,1,2,3,4\), the values of both \(x^d\) and \((m+1)x\) are \(0,1,2,3,4\) in all three tables. The values of \(mx^2\) and \(mx\) are \(0,2,2,2,2\) for 177 and \(0,3,3,3,4\) for 264 and 265. This verifies all three identities.

For the fourth row, Appendix~\ref{app:maps} gives pairs of surjections from subalgebras of powers. They show that two five-element entries generate the variety of \(\U4{024}\), nine that of \(\U4{029}\), and eight that of \(\U4{034}\). The three four-element generators are finitely based \cite[Table~18]{Four}.

Of the 82 remaining entries, 37 carry code L and satisfy Theorem~\ref{th:lattice}. For the other 40 positive entries the proof column of Appendix~\ref{app:tables} refers to Sections~\ref{sec:prime}--\ref{sec:square}, including the indicated transfers by opposite multiplication or by the maps in Appendix~\ref{app:maps}. When a criterion requires a finitely based image \(h(A)\), the last column gives either the trivial image or a finitely based idempotent entry. For \(170,257\) the image is \(A_{1890}\), and for \(173,261\) it is \(A_{1892}\), up to binary isomorphism. Both images are nonfinitely based, so Lemma~\ref{le:image} settles these four entries. Theorem~\ref{th:cycle} settles 260. Proposition~\ref{pr:constants} gives the result in both signatures.

The resulting counts, before combining the two additive cases, are
\[
 \begin{array}{c|rr|rr}
 &\multicolumn{2}{c|}{x+x=x}&\multicolumn{2}{c}{x+x=x\ \text{fails}}\\
 |A|&\text{FB}&\text{NFB}&\text{FB}&\text{NFB}\\\hline
 2&1&0&1&0\\3&3&0&3&0\\4&18&2&20&0\\5&118&31&141&5
 \end{array}
\]
The NFB indices at order four are \(019,022\). At order five they are
\[
\begin{gathered}
073,081,085,091,093,100,102,103,107,108,110,111,\\
120,121,122,123,124,125,127,129,132,138,139,140,\\
142,143,144,145,146,147,148,170,173,257,260,261.
\end{gathered}
\]
The row totals \(2,6,40,295\) are the numbers of isomorphism types in \cite[Table~1]{EMR}. At order five the two parts give \(118+141=259\) FB and \(31+5=36\) NFB types. Summing over the four orders gives 305 FB and 38 NFB types.
\end{proof}

\begin{cor}\label{cor:sole}
Among unital semirings \(A\) with \(2\le |A|\le5\), \(\U5{260}\) is the unique isomorphism type for which \(A\) is nonfinitely based and \(60A\) is finitely based.
\end{cor}
\begin{proof}
Theorem~\ref{th:cycle} and Lemma~\ref{le:chainimage} give both assertions for \(\U5{260}\). If addition is idempotent, \(60A=A\). The four other nonidempotent negative cases have images \(\U4{019}\) or \(\U4{022}\), both nonfinitely based by Section~\ref{sec:idem}.
\end{proof}

\section*{Use of AI tools}
The author used an AI assistant in drafting and typesetting the manuscript and in checking the finite operation tables. The author reviewed and edited the resulting text and takes full responsibility for this article.

\appendix
\section{Explicit maps between generators of the same variety}\label{app:maps}
A row with source \(S\) and target \(T\) in Table~\ref{tab:maps} specifies a surjective homomorphism \(D\to T\), where \(D\le S^d\) and \(d\) is the length of the tuples in the row. The blocks between vertical bars are the fibres \(F_0,\ldots,F_{|T|-1}\) in that order, and \(D\) is their union. Each fibre is nonempty, \(0^d\in F_0\), and \(1^d\in F_1\). For \(*\) equal to addition or multiplication, the coordinatewise operation satisfies \(F_i*F_j\subseteq F_{i*j}\), with \(i*j\) computed in \(T\). These inclusions prove both closure of \(D\) and preservation of the operations. Each pair of consecutive rows gives equality of the two generated varieties.

The first 19 pairs connect order five to order four. The remaining three pairs connect five-element generators. To identify the four-element sources in \cite[Table~18]{Four}, send the labels \(0,1,2,3\) of \(\U4{024}\) to \(0,1,2,3\) in \(A_{1461}\). For \(\U4{029}\) and \(\U4{034}\), send the same labels to \(0,2,1,3\) in \(A_{1943}\) and \(A_{1940}\), respectively. These are isomorphisms of the two binary operations.

For example, the domain of the first map consists of the diagonal elements \(00,11,22\) and the elements \(03,02\) of \(\U4{024}^2\). On the diagonal \(11+11=22,\ 11+22=11,\ 22+22=22\). Either nonzero diagonal element absorbs both off-diagonal elements under addition. The other sums are \(03+03=00,\ 03+02=02,\ 02+02=02\). Multiplication by \(22\) fixes \(22,02\) and kills \(03\). The off-diagonal products are \(03^2=03\cdot02=00,\ 02^2=02\). Together with zero and unit these give exactly the table of \(\U5{151}\) in the displayed order. Conversely its elements \(0,1,2,3\) form a copy of \(\U4{024}\) as in the second row.

\begingroup\small\setlength{\tabcolsep}{6pt}
\begin{longtable}{@{}lll@{}}
\caption{Fibres of surjective homomorphisms.}\label{tab:maps}\\
\toprule Source&Target&Fibres in target order\\\midrule\endfirsthead
\toprule Source&Target&Fibres in target order\\\midrule\endhead
\midrule\multicolumn{3}{r}{\itshape Continued on the next page}\\\endfoot
\bottomrule\endlastfoot
\texttt{4-024}&\texttt{5-151}&\( \mathtt{00}\mid \mathtt{11}\mid \mathtt{22}\mid \mathtt{03}\mid \mathtt{02} \)\\*
\texttt{5-151}&\texttt{4-024}&\( \mathtt{0}\mid \mathtt{1}\mid \mathtt{2}\mid \mathtt{3} \)\\
\texttt{4-024}&\texttt{5-162}&\( \mathtt{00}\mid \mathtt{11}\mid \mathtt{22}\mid \mathtt{20}\mid \mathtt{23} \)\\*
\texttt{5-162}&\texttt{4-024}&\( \mathtt{0,3}\mid \mathtt{1}\mid \mathtt{2}\mid \mathtt{4} \)\\
\texttt{4-029}&\texttt{5-180}&\( \mathtt{00}\mid \mathtt{11}\mid \mathtt{22}\mid \mathtt{33}\mid \mathtt{03} \)\\*
\texttt{5-180}&\texttt{4-029}&\( \mathtt{0}\mid \mathtt{1}\mid \mathtt{2}\mid \mathtt{3} \)\\
\texttt{4-029}&\texttt{5-181}&\( \mathtt{00}\mid \mathtt{11,12}\mid \mathtt{22}\mid \mathtt{02,32}\mid \mathtt{30} \)\\*
\texttt{5-181}&\texttt{4-029}&\( \mathtt{0}\mid \mathtt{1}\mid \mathtt{2}\mid \mathtt{4} \)\\
\texttt{4-029}&\texttt{5-184}&\( \mathtt{00}\mid \mathtt{11,12}\mid \mathtt{22}\mid \mathtt{02}\mid \mathtt{03} \)\\*
\texttt{5-184}&\texttt{4-029}&\( \mathtt{0}\mid \mathtt{1}\mid \mathtt{2}\mid \mathtt{4} \)\\
\texttt{4-029}&\texttt{5-187}&\( \mathtt{00}\mid \mathtt{11,21}\mid \mathtt{22}\mid \mathtt{23}\mid \mathtt{20} \)\\*
\texttt{5-187}&\texttt{4-029}&\( \mathtt{0,4}\mid \mathtt{1}\mid \mathtt{2}\mid \mathtt{3} \)\\
\texttt{4-029}&\texttt{5-190}&\( \mathtt{00}\mid \mathtt{11}\mid \mathtt{01,02,12,22,32}\mid \mathtt{03}\mid \mathtt{31} \)\\*
\texttt{5-190}&\texttt{4-029}&\( \mathtt{0}\mid \mathtt{1}\mid \mathtt{2}\mid \mathtt{3} \)\\
\texttt{4-029}&\texttt{5-191}&\( \mathtt{00}\mid \mathtt{11}\mid \mathtt{22}\mid \mathtt{03}\mid \mathtt{12} \)\\*
\texttt{5-191}&\texttt{4-029}&\( \mathtt{0}\mid \mathtt{1}\mid \mathtt{2}\mid \mathtt{3} \)\\
\texttt{4-034}&\texttt{5-195}&\( \mathtt{00}\mid \mathtt{11,12}\mid \mathtt{22}\mid \mathtt{03}\mid \mathtt{33} \)\\*
\texttt{5-195}&\texttt{4-034}&\( \mathtt{0}\mid \mathtt{1}\mid \mathtt{2}\mid \mathtt{4} \)\\
\texttt{4-029}&\texttt{5-197}&\( \mathtt{00}\mid \mathtt{11}\mid \mathtt{21,22}\mid \mathtt{03}\mid \mathtt{20,23} \)\\*
\texttt{5-197}&\texttt{4-029}&\( \mathtt{0}\mid \mathtt{1}\mid \mathtt{2}\mid \mathtt{3} \)\\
\texttt{4-029}&\texttt{5-200}&\( \mathtt{00}\mid \mathtt{11}\mid \mathtt{12,22}\mid \mathtt{03}\mid \mathtt{02} \)\\*
\texttt{5-200}&\texttt{4-029}&\( \mathtt{0}\mid \mathtt{1}\mid \mathtt{2}\mid \mathtt{3} \)\\
\texttt{4-034}&\texttt{5-201}&\( \mathtt{00}\mid \mathtt{11,21}\mid \mathtt{22}\mid \mathtt{20}\mid \mathtt{23} \)\\*
\texttt{5-201}&\texttt{4-034}&\( \mathtt{0,3}\mid \mathtt{1}\mid \mathtt{2}\mid \mathtt{4} \)\\
\texttt{4-034}&\texttt{5-225}&\( \mathtt{00}\mid \mathtt{11}\mid \mathtt{10,20,21,22,23}\mid \mathtt{13}\mid \mathtt{30} \)\\*
\texttt{5-225}&\texttt{4-034}&\( \mathtt{0}\mid \mathtt{1}\mid \mathtt{2}\mid \mathtt{4} \)\\
\texttt{4-034}&\texttt{5-227}&\( \mathtt{00}\mid \mathtt{11}\mid \mathtt{22}\mid \mathtt{12}\mid \mathtt{33} \)\\*
\texttt{5-227}&\texttt{4-034}&\( \mathtt{0}\mid \mathtt{1}\mid \mathtt{2}\mid \mathtt{4} \)\\
\texttt{4-034}&\texttt{5-232}&\( \mathtt{00}\mid \mathtt{11}\mid \mathtt{12,22}\mid \mathtt{33}\mid \mathtt{03} \)\\*
\texttt{5-232}&\texttt{4-034}&\( \mathtt{0}\mid \mathtt{1}\mid \mathtt{2}\mid \mathtt{3} \)\\
\texttt{4-034}&\texttt{5-233}&\( \mathtt{00}\mid \mathtt{11}\mid \mathtt{12,21,22}\mid \mathtt{02,32}\mid \mathtt{30} \)\\*
\texttt{5-233}&\texttt{4-034}&\( \mathtt{0}\mid \mathtt{1}\mid \mathtt{2}\mid \mathtt{4} \)\\
\texttt{4-034}&\texttt{5-236}&\( \mathtt{00}\mid \mathtt{11}\mid \mathtt{12,22}\mid \mathtt{02}\mid \mathtt{03} \)\\*
\texttt{5-236}&\texttt{4-034}&\( \mathtt{0}\mid \mathtt{1}\mid \mathtt{2}\mid \mathtt{4} \)\\
\texttt{4-029}&\texttt{5-239}&\( \mathtt{00}\mid \mathtt{11}\mid \mathtt{21,22}\mid \mathtt{23}\mid \mathtt{20} \)\\*
\texttt{5-239}&\texttt{4-029}&\( \mathtt{00,04}\mid \mathtt{11,12}\mid \mathtt{22}\mid \mathtt{03} \)\\
\texttt{4-034}&\texttt{5-244}&\( \mathtt{00}\mid \mathtt{11}\mid \mathtt{22}\mid \mathtt{12}\mid \mathtt{03} \)\\*
\texttt{5-244}&\texttt{4-034}&\( \mathtt{0}\mid \mathtt{1}\mid \mathtt{2,3}\mid \mathtt{4} \)\\
\texttt{5-150}&\texttt{5-161}&\( \mathtt{00}\mid \mathtt{11}\mid \mathtt{22}\mid \mathtt{04}\mid \mathtt{34} \)\\*
\texttt{5-161}&\texttt{5-150}&\( \mathtt{00,03}\mid \mathtt{11}\mid \mathtt{22}\mid \mathtt{04}\mid \mathtt{33,34} \)\\
\texttt{5-182}&\texttt{5-199}&\( \mathtt{00}\mid \mathtt{11}\mid \mathtt{21,22}\mid \mathtt{04}\mid \mathtt{23} \)\\*
\texttt{5-199}&\texttt{5-182}&\( \mathtt{00}\mid \mathtt{11,12}\mid \mathtt{22}\mid \mathtt{04}\mid \mathtt{03} \)\\
\texttt{5-183}&\texttt{5-198}&\( \mathtt{00}\mid \mathtt{11}\mid \mathtt{21,22}\mid \mathtt{04}\mid \mathtt{23} \)\\*
\texttt{5-198}&\texttt{5-183}&\( \mathtt{00}\mid \mathtt{11,12}\mid \mathtt{22}\mid \mathtt{04}\mid \mathtt{03} \)\\

\end{longtable}\endgroup

\section{The operation tables and their proofs}\label{app:tables}
Fix the labels \(0,1\) for the zero and unit. Among the simultaneous relabellings fixing them, take the lexicographically least ordered pair of full row-major operation strings, addition first. At each order arrange these pairs in increasing order, starting at one. This defines \(\U n j\). Its printed identifier \(n\text{-}j\) uses three digits for \(j\). To recover the addition from Table~\ref{tab:catalogue}, insert its zero row and column, and read the first string on the cells \(1\le i\le j<n\), in increasing row and then column order. Reflect across the diagonal. In multiplication the zero and unit rows and columns are prescribed. The second string gives the remaining cells \(2\le i,j<n\) in ordinary row order, with a dash for an empty string. For example, the codes for \(\U5{260}\) are \(2234234333\) and \(233333333\). They reconstruct the two tables in Section~\ref{sec:cycle}. The five-element entries retain opposite multiplications as separate types whenever they are nonisomorphic.

For a commutative monoid \((X,+,0)\) and \(1\ne0\) in \(X\), set \(L_x(y)=xy\). Each row \(L_x\) is an additive monoid endomorphism and the rows satisfy
\[
 L_0=0,\quad L_1=\mathrm{id},\quad L_x(1)=x,\quad
 L_{x+y}=L_x+L_y,\quad L_{L_x(y)}=L_x\circ L_y .
\]
Conversely, the additivity of the rows and of \(x\mapsto L_x\) gives the two distributive laws. The last equality evaluated at \(z\) gives \((xy)z=x(yz)\), and the first three conditions give the zero and unit. The additive tables are specified by their upper triangles subject to \((x+y)+z=(y+z)+x=(z+x)+y\) for every unordered triple. Two pairs of tables represent the same semiring precisely when one of the at most six permutations fixing \(0,1\) carries one pair to the other. Thus the distinct rows of Table~\ref{tab:catalogue}, together with the four totals in \cite{EMR}, give all isomorphism types.

In an idempotent row \(Wj/\pi\) gives a binary isomorphism to the five-element algebra numbered \(j\) in \cite[\S22]{Wang}. The five digits of \(\pi\) are the images of the labels in increasing order. Starting at order \(n<5\), adjoin new absorbing zeros with successive labels \(n,n+1,\ldots,4\). Index \(j\) occurs in Appendix~A of that paper precisely when the row is nonfinitely based. In a nonidempotent row \(E\,n\text{-}j/\sigma\) gives an isomorphism from \(\U n j\) onto \(h(A)\). The digits of \(\sigma\) are the images in \(A\) of \(0,1,\ldots,n-1\). The notation \(E1\) denotes the one-element image.

The third column identifies the argument for each row.
\begin{center}\small
\begin{tabular}{@{}lp{.73\linewidth}@{}}
\toprule
Code&Argument\\\midrule
I, S&Idempotent classification, with S also denoting the four negative quotients in Section~\ref{sec:idem}.\\
L, F, B&Theorem~\ref{th:lattice}, Proposition~\ref{pr:field}, Proposition~\ref{pr:band}, respectively.\\
M&Two nonzero positions, Section~\ref{sec:prime}.\\
D, N7&Square-zero component, Section~\ref{sec:square}, with transfers in Appendix~\ref{app:maps}.\\
W, N4&Commutative square-zero marker, Section~\ref{sec:markers}.\\
V29, V34&Same variety as \(\U4{029}\) or \(\U4{034}\), respectively, by Appendix~\ref{app:maps}.\\
N1, N2, N3&Bounded exceptional set, three-element image, or product of two distinct occurrences, Section~\ref{sec:abs}.\\
N5&Prefixes before simple letters, Section~\ref{sec:markers}, including opposites and transfers.\\
N6&Parity at exact supports, Section~\ref{sec:parity}, also used for 276 (N2).\\
N8&Cycle obstruction, Section~\ref{sec:cycle}.\\\bottomrule
\end{tabular}\end{center}
\begingroup\small\setlength{\tabcolsep}{5.3pt}
\begin{longtable}{@{}lllrrl@{}}
\caption{All unital semirings of orders two through five.}\label{tab:catalogue}\\
\toprule Type&Basis&Proof&Addition&Multiplication&Reference or image\\\midrule\endfirsthead
\toprule Type&Basis&Proof&Addition&Multiplication&Reference or image\\\midrule\endhead
\midrule\multicolumn{6}{r}{\itshape Continued on the next page}\\\endfoot
\bottomrule\endlastfoot

\texttt{2-001}&FB&L&\texttt{0}&---&E\,1\\
\texttt{2-002}&FB&I&\texttt{1}&---&W\,\texttt{7261/04123}\\
\texttt{3-001}&FB&I&\texttt{112}&\texttt{0}&W\,\texttt{9712/14023}\\
\texttt{3-002}&FB&I&\texttt{112}&\texttt{2}&W\,\texttt{7261/14023}\\
\texttt{3-003}&FB&I&\texttt{122}&\texttt{2}&W\,\texttt{7494/10423}\\
\texttt{3-004}&FB&L&\texttt{201}&\texttt{1}&E\,1\\
\texttt{3-005}&FB&L&\texttt{212}&\texttt{2}&E\,\texttt{2-002/02}\\
\texttt{3-006}&FB&L&\texttt{222}&\texttt{2}&E\,\texttt{2-002/02}\\
\texttt{4-001}&FB&L&\texttt{032010}&\texttt{0221}&E\,1\\
\texttt{4-002}&FB&L&\texttt{032010}&\texttt{2003}&E\,1\\
\texttt{4-003}&FB&L&\texttt{032010}&\texttt{3112}&E\,1\\
\texttt{4-004}&FB&I&\texttt{111213}&\texttt{2003}&W\,\texttt{7083/14302}\\
\texttt{4-005}&FB&I&\texttt{111223}&\texttt{0000}&W\,\texttt{10411/24013}\\
\texttt{4-006}&FB&I&\texttt{111223}&\texttt{2000}&W\,\texttt{8553/24013}\\
\texttt{4-007}&FB&I&\texttt{111223}&\texttt{2030}&W\,\texttt{8542/24013}\\
\texttt{4-008}&FB&I&\texttt{111223}&\texttt{2300}&W\,\texttt{7309/24013}\\
\texttt{4-009}&FB&I&\texttt{111223}&\texttt{2330}&W\,\texttt{7292/24013}\\
\texttt{4-010}&FB&I&\texttt{111223}&\texttt{2333}&W\,\texttt{7261/24013}\\
\texttt{4-011}&FB&I&\texttt{111223}&\texttt{3000}&W\,\texttt{10059/24013}\\
\texttt{4-012}&FB&I&\texttt{111223}&\texttt{3333}&W\,\texttt{9712/24013}\\
\texttt{4-013}&FB&I&\texttt{113233}&\texttt{0223}&W\,\texttt{7621/20143}\\
\texttt{4-014}&FB&I&\texttt{113233}&\texttt{2223}&W\,\texttt{7494/20143}\\
\texttt{4-015}&FB&I&\texttt{113233}&\texttt{2233}&W\,\texttt{7495/20143}\\
\texttt{4-016}&FB&I&\texttt{113233}&\texttt{2323}&W\,\texttt{7536/20143}\\
\texttt{4-017}&FB&I&\texttt{113233}&\texttt{2333}&W\,\texttt{7537/20143}\\
\texttt{4-018}&FB&I&\texttt{122223}&\texttt{2221}&W\,\texttt{7473/10432}\\
\texttt{4-019}&NFB&S&\texttt{122223}&\texttt{2222}&W\,\texttt{7475/10432}\\
\texttt{4-020}&FB&I&\texttt{122223}&\texttt{2330}&W\,\texttt{7474/10432}\\
\texttt{4-021}&FB&I&\texttt{122223}&\texttt{2333}&W\,\texttt{7024/13402}\\
\texttt{4-022}&NFB&S&\texttt{123223}&\texttt{2222}&W\,\texttt{11225/21403}\\
\texttt{4-023}&FB&I&\texttt{123223}&\texttt{2223}&W\,\texttt{4806/21403}\\
\texttt{4-024}&FB&D&\texttt{211220}&\texttt{2000}&E\,\texttt{2-002/02}\\
\texttt{4-025}&FB&F&\texttt{211223}&\texttt{2330}&E\,\texttt{3-001/023}\\
\texttt{4-026}&FB&L&\texttt{211223}&\texttt{2333}&E\,\texttt{3-002/023}\\
\texttt{4-027}&FB&L&\texttt{212210}&\texttt{2003}&E\,\texttt{2-002/02}\\
\texttt{4-028}&FB&F&\texttt{213233}&\texttt{2333}&E\,\texttt{3-003/023}\\
\texttt{4-029}&FB&W&\texttt{221223}&\texttt{2330}&E\,\texttt{3-001/023}\\
\texttt{4-030}&FB&L&\texttt{221223}&\texttt{2333}&E\,\texttt{3-002/023}\\
\texttt{4-031}&FB&L&\texttt{222222}&\texttt{2221}&E\,\texttt{2-002/02}\\
\texttt{4-032}&FB&L&\texttt{222222}&\texttt{2222}&E\,\texttt{2-002/02}\\
\texttt{4-033}&FB&L&\texttt{222222}&\texttt{2223}&E\,\texttt{2-002/02}\\
\texttt{4-034}&FB&W&\texttt{222223}&\texttt{2330}&E\,\texttt{3-001/023}\\
\texttt{4-035}&FB&L&\texttt{222223}&\texttt{2333}&E\,\texttt{3-002/023}\\
\texttt{4-036}&FB&B&\texttt{223233}&\texttt{2333}&E\,\texttt{3-003/023}\\
\texttt{4-037}&FB&L&\texttt{230012}&\texttt{0221}&E\,1\\
\texttt{4-038}&FB&L&\texttt{231123}&\texttt{1333}&E\,\texttt{2-002/03}\\
\texttt{4-039}&FB&L&\texttt{232232}&\texttt{2223}&E\,\texttt{2-002/02}\\
\texttt{4-040}&FB&L&\texttt{233333}&\texttt{3333}&E\,\texttt{2-002/03}\\
\texttt{5-001}&FB&I&\texttt{1111212334}&\texttt{200434400}&W\,\texttt{7087/24301}\\
\texttt{5-002}&FB&I&\texttt{1111212334}&\texttt{244434444}&W\,\texttt{7083/24301}\\
\texttt{5-003}&FB&I&\texttt{1111222324}&\texttt{000000000}&W\,\texttt{10660/34021}\\
\texttt{5-004}&FB&I&\texttt{1111222324}&\texttt{234330404}&W\,\texttt{7280/34021}\\
\texttt{5-005}&FB&I&\texttt{1111222324}&\texttt{330330000}&W\,\texttt{9896/34012}\\
\texttt{5-006}&FB&I&\texttt{1111222334}&\texttt{000000000}&W\,\texttt{10661/34012}\\
\texttt{5-007}&FB&I&\texttt{1111222334}&\texttt{200000000}&W\,\texttt{8759/34012}\\
\texttt{5-008}&FB&I&\texttt{1111222334}&\texttt{200300000}&W\,\texttt{8739/34012}\\
\texttt{5-009}&FB&I&\texttt{1111222334}&\texttt{200300400}&W\,\texttt{8731/34012}\\
\texttt{5-010}&FB&I&\texttt{1111222334}&\texttt{200400400}&W\,\texttt{8747/34012}\\
\texttt{5-011}&FB&I&\texttt{1111222334}&\texttt{230000000}&W\,\texttt{8017/34012}\\
\texttt{5-012}&FB&I&\texttt{1111222334}&\texttt{230300000}&W\,\texttt{8011/34012}\\
\texttt{5-013}&FB&I&\texttt{1111222334}&\texttt{230300400}&W\,\texttt{8007/34012}\\
\texttt{5-014}&FB&I&\texttt{1111222334}&\texttt{230330000}&W\,\texttt{8001/34012}\\
\texttt{5-015}&FB&I&\texttt{1111222334}&\texttt{230330400}&W\,\texttt{7997/34012}\\
\texttt{5-016}&FB&I&\texttt{1111222334}&\texttt{230330440}&W\,\texttt{7993/34012}\\
\texttt{5-017}&FB&I&\texttt{1111222334}&\texttt{234000000}&W\,\texttt{7321/34012}\\
\texttt{5-018}&FB&I&\texttt{1111222334}&\texttt{234300000}&W\,\texttt{7304/34012}\\
\texttt{5-019}&FB&I&\texttt{1111222334}&\texttt{234300400}&W\,\texttt{7301/34012}\\
\texttt{5-020}&FB&I&\texttt{1111222334}&\texttt{234330000}&W\,\texttt{7284/34012}\\
\texttt{5-021}&FB&I&\texttt{1111222334}&\texttt{234330400}&W\,\texttt{7282/34012}\\
\texttt{5-022}&FB&I&\texttt{1111222334}&\texttt{234330440}&W\,\texttt{7277/34012}\\
\texttt{5-023}&FB&I&\texttt{1111222334}&\texttt{234334000}&W\,\texttt{7269/34012}\\
\texttt{5-024}&FB&I&\texttt{1111222334}&\texttt{234334400}&W\,\texttt{7267/34012}\\
\texttt{5-025}&FB&I&\texttt{1111222334}&\texttt{234334440}&W\,\texttt{7264/34012}\\
\texttt{5-026}&FB&I&\texttt{1111222334}&\texttt{234334444}&W\,\texttt{7261/34012}\\
\texttt{5-027}&FB&I&\texttt{1111222334}&\texttt{234340400}&W\,\texttt{7295/34012}\\
\texttt{5-028}&FB&I&\texttt{1111222334}&\texttt{234344444}&W\,\texttt{7292/34012}\\
\texttt{5-029}&FB&I&\texttt{1111222334}&\texttt{234400400}&W\,\texttt{7316/34012}\\
\texttt{5-030}&FB&I&\texttt{1111222334}&\texttt{234444444}&W\,\texttt{7309/34012}\\
\texttt{5-031}&FB&I&\texttt{1111222334}&\texttt{244000000}&W\,\texttt{8569/34012}\\
\texttt{5-032}&FB&I&\texttt{1111222334}&\texttt{244300400}&W\,\texttt{8546/34012}\\
\texttt{5-033}&FB&I&\texttt{1111222334}&\texttt{244344444}&W\,\texttt{8542/34012}\\
\texttt{5-034}&FB&I&\texttt{1111222334}&\texttt{244400400}&W\,\texttt{8563/34012}\\
\texttt{5-035}&FB&I&\texttt{1111222334}&\texttt{244444444}&W\,\texttt{8553/34012}\\
\texttt{5-036}&FB&I&\texttt{1111222334}&\texttt{300000000}&W\,\texttt{10090/34012}\\
\texttt{5-037}&FB&I&\texttt{1111222334}&\texttt{330330000}&W\,\texttt{9897/34012}\\
\texttt{5-038}&FB&I&\texttt{1111222334}&\texttt{330330440}&W\,\texttt{9892/34012}\\
\texttt{5-039}&FB&I&\texttt{1111222334}&\texttt{334334000}&W\,\texttt{9716/34012}\\
\texttt{5-040}&FB&I&\texttt{1111222334}&\texttt{334334440}&W\,\texttt{9714/34012}\\
\texttt{5-041}&FB&I&\texttt{1111222334}&\texttt{334334444}&W\,\texttt{9712/34012}\\
\texttt{5-042}&FB&I&\texttt{1111222334}&\texttt{340400000}&W\,\texttt{10078/34012}\\
\texttt{5-043}&FB&I&\texttt{1111222334}&\texttt{344444444}&W\,\texttt{10059/34012}\\
\texttt{5-044}&FB&I&\texttt{1111222334}&\texttt{400000000}&W\,\texttt{10551/34012}\\
\texttt{5-045}&FB&I&\texttt{1111222334}&\texttt{400400000}&W\,\texttt{10550/34012}\\
\texttt{5-046}&FB&I&\texttt{1111222334}&\texttt{440000000}&W\,\texttt{10504/34012}\\
\texttt{5-047}&FB&I&\texttt{1111222334}&\texttt{440400000}&W\,\texttt{10503/34012}\\
\texttt{5-048}&FB&I&\texttt{1111222334}&\texttt{440440000}&W\,\texttt{10501/34012}\\
\texttt{5-049}&FB&I&\texttt{1111222334}&\texttt{444444444}&W\,\texttt{10411/34012}\\
\texttt{5-050}&FB&I&\texttt{1114224344}&\texttt{002002224}&W\,\texttt{7644/30124}\\
\texttt{5-051}&FB&I&\texttt{1114224344}&\texttt{002002234}&W\,\texttt{7645/30124}\\
\texttt{5-052}&FB&I&\texttt{1114224344}&\texttt{002003224}&W\,\texttt{7647/30124}\\
\texttt{5-053}&FB&I&\texttt{1114224344}&\texttt{002003234}&W\,\texttt{7648/30124}\\
\texttt{5-054}&FB&I&\texttt{1114224344}&\texttt{202003234}&W\,\texttt{7589/30124}\\
\texttt{5-055}&FB&I&\texttt{1114224344}&\texttt{202303234}&W\,\texttt{7587/30124}\\
\texttt{5-056}&FB&I&\texttt{1114224344}&\texttt{232003234}&W\,\texttt{7500/30124}\\
\texttt{5-057}&FB&I&\texttt{1114224344}&\texttt{232303234}&W\,\texttt{7497/30124}\\
\texttt{5-058}&FB&I&\texttt{1114224344}&\texttt{232303434}&W\,\texttt{7498/30124}\\
\texttt{5-059}&FB&I&\texttt{1114224344}&\texttt{232333234}&W\,\texttt{7494/30124}\\
\texttt{5-060}&FB&I&\texttt{1114224344}&\texttt{232333434}&W\,\texttt{7495/30124}\\
\texttt{5-061}&FB&I&\texttt{1114224344}&\texttt{234303234}&W\,\texttt{7556/30124}\\
\texttt{5-062}&FB&I&\texttt{1114224344}&\texttt{234303434}&W\,\texttt{7557/30124}\\
\texttt{5-063}&FB&I&\texttt{1114224344}&\texttt{234333234}&W\,\texttt{7536/30124}\\
\texttt{5-064}&FB&I&\texttt{1114224344}&\texttt{234333434}&W\,\texttt{7537/30124}\\
\texttt{5-065}&FB&I&\texttt{1114224344}&\texttt{234333444}&W\,\texttt{7538/30124}\\
\texttt{5-066}&FB&I&\texttt{1114224344}&\texttt{234334434}&W\,\texttt{7545/30124}\\
\texttt{5-067}&FB&I&\texttt{1114224344}&\texttt{234334444}&W\,\texttt{7546/30124}\\
\texttt{5-068}&FB&I&\texttt{1114224344}&\texttt{302003234}&W\,\texttt{7634/30124}\\
\texttt{5-069}&FB&I&\texttt{1114224344}&\texttt{332333234}&W\,\texttt{7621/30124}\\
\texttt{5-070}&FB&I&\texttt{1114224344}&\texttt{334334444}&W\,\texttt{7625/30124}\\
\texttt{5-071}&FB&I&\texttt{1133233334}&\texttt{220234044}&W\,\texttt{7482/20143}\\
\texttt{5-072}&FB&I&\texttt{1133233334}&\texttt{234333432}&W\,\texttt{7523/20143}\\
\texttt{5-073}&NFB&S&\texttt{1133233334}&\texttt{234333433}&W\,\texttt{7526/20143}\\
\texttt{5-074}&FB&I&\texttt{1133233334}&\texttt{234334440}&W\,\texttt{7524/20143}\\
\texttt{5-075}&FB&I&\texttt{1133233334}&\texttt{234334444}&W\,\texttt{7525/20143}\\
\texttt{5-076}&FB&I&\texttt{1133234334}&\texttt{020234040}&W\,\texttt{7616/20143}\\
\texttt{5-077}&FB&I&\texttt{1133234334}&\texttt{020234042}&W\,\texttt{7615/20143}\\
\texttt{5-078}&FB&I&\texttt{1133234334}&\texttt{020234044}&W\,\texttt{7617/20143}\\
\texttt{5-079}&FB&I&\texttt{1133234334}&\texttt{020234244}&W\,\texttt{7053/23140}\\
\texttt{5-080}&FB&I&\texttt{1133234334}&\texttt{022233231}&W\,\texttt{7609/20143}\\
\texttt{5-081}&NFB&S&\texttt{1133234334}&\texttt{022233233}&W\,\texttt{7610/20143}\\
\texttt{5-082}&FB&I&\texttt{1133234334}&\texttt{022234044}&W\,\texttt{7611/20143}\\
\texttt{5-083}&FB&I&\texttt{1133234334}&\texttt{022234244}&W\,\texttt{7040/23140}\\
\texttt{5-084}&FB&I&\texttt{1133234334}&\texttt{222233231}&W\,\texttt{7473/20143}\\
\texttt{5-085}&NFB&S&\texttt{1133234334}&\texttt{222233233}&W\,\texttt{7475/20143}\\
\texttt{5-086}&FB&I&\texttt{1133234334}&\texttt{222234242}&W\,\texttt{7474/20143}\\
\texttt{5-087}&FB&I&\texttt{1133234334}&\texttt{222234244}&W\,\texttt{7024/23140}\\
\texttt{5-088}&FB&I&\texttt{1133234334}&\texttt{222434444}&W\,\texttt{4180/23140}\\
\texttt{5-089}&FB&I&\texttt{1133234334}&\texttt{244234244}&W\,\texttt{7004/23140}\\
\texttt{5-090}&FB&I&\texttt{1133234334}&\texttt{244434444}&W\,\texttt{4169/23140}\\
\texttt{5-091}&NFB&S&\texttt{1134234334}&\texttt{022233233}&W\,\texttt{11226/31240}\\
\texttt{5-092}&FB&I&\texttt{1134234334}&\texttt{022233234}&W\,\texttt{4853/31240}\\
\texttt{5-093}&NFB&S&\texttt{1134234334}&\texttt{222233233}&W\,\texttt{11225/31240}\\
\texttt{5-094}&FB&I&\texttt{1134234334}&\texttt{222233234}&W\,\texttt{4806/31240}\\
\texttt{5-095}&FB&I&\texttt{1134234334}&\texttt{222333234}&W\,\texttt{4810/31240}\\
\texttt{5-096}&FB&I&\texttt{1134234334}&\texttt{232233234}&W\,\texttt{4823/31240}\\
\texttt{5-097}&FB&I&\texttt{1134234334}&\texttt{232333234}&W\,\texttt{4826/31240}\\
\texttt{5-098}&FB&I&\texttt{1134234334}&\texttt{232333434}&W\,\texttt{3504/31240}\\
\texttt{5-099}&FB&I&\texttt{1134234334}&\texttt{234333234}&W\,\texttt{4771/31240}\\
\texttt{5-100}&NFB&S&\texttt{1134234334}&\texttt{234333433}&W\,\texttt{10985/31240}\\
\texttt{5-101}&FB&I&\texttt{1134234334}&\texttt{234333434}&W\,\texttt{3495/31240}\\
\texttt{5-102}&NFB&S&\texttt{1222222324}&\texttt{222222222}&W\,\texttt{7458/10432}\\
\texttt{5-103}&NFB&S&\texttt{1222222324}&\texttt{222222223}&W\,\texttt{7456/10432}\\
\texttt{5-104}&FB&I&\texttt{1222222324}&\texttt{222241213}&W\,\texttt{7455/10432}\\
\texttt{5-105}&FB&I&\texttt{1222222324}&\texttt{224214440}&W\,\texttt{7451/10423}\\
\texttt{5-106}&FB&I&\texttt{1222222324}&\texttt{224214444}&W\,\texttt{5969/12430}\\
\texttt{5-107}&NFB&S&\texttt{1222222324}&\texttt{224224440}&W\,\texttt{7453/10432}\\
\texttt{5-108}&NFB&S&\texttt{1222222324}&\texttt{224224444}&W\,\texttt{5972/12430}\\
\texttt{5-109}&FB&I&\texttt{1222222324}&\texttt{234330404}&W\,\texttt{6135/12430}\\
\texttt{5-110}&NFB&S&\texttt{1222222334}&\texttt{222222222}&W\,\texttt{13040/23401}\\
\texttt{5-111}&NFB&S&\texttt{1222222334}&\texttt{233333333}&W\,\texttt{4121/23401}\\
\texttt{5-112}&FB&I&\texttt{1222222334}&\texttt{234300400}&W\,\texttt{10144/23401}\\
\texttt{5-113}&FB&I&\texttt{1222222334}&\texttt{234330400}&W\,\texttt{8403/23401}\\
\texttt{5-114}&FB&I&\texttt{1222222334}&\texttt{234330440}&W\,\texttt{8383/23401}\\
\texttt{5-115}&FB&I&\texttt{1222222334}&\texttt{234334400}&W\,\texttt{7054/23401}\\
\texttt{5-116}&FB&I&\texttt{1222222334}&\texttt{234334440}&W\,\texttt{7041/23401}\\
\texttt{5-117}&FB&I&\texttt{1222222334}&\texttt{234334444}&W\,\texttt{7025/23401}\\
\texttt{5-118}&FB&I&\texttt{1222222334}&\texttt{234340400}&W\,\texttt{10032/23401}\\
\texttt{5-119}&FB&I&\texttt{1222222334}&\texttt{234344444}&W\,\texttt{9593/23401}\\
\texttt{5-120}&NFB&S&\texttt{1224222324}&\texttt{222222222}&W\,\texttt{11245/21430}\\
\texttt{5-121}&NFB&S&\texttt{1224222324}&\texttt{222222224}&W\,\texttt{5060/21430}\\
\texttt{5-122}&NFB&S&\texttt{1224222324}&\texttt{222222234}&W\,\texttt{4788/21430}\\
\texttt{5-123}&NFB&S&\texttt{1224222324}&\texttt{222223224}&W\,\texttt{5053/21430}\\
\texttt{5-124}&NFB&S&\texttt{1224222324}&\texttt{222223234}&W\,\texttt{4785/21430}\\
\texttt{5-125}&NFB&S&\texttt{1224222324}&\texttt{222242222}&W\,\texttt{11242/21430}\\
\texttt{5-126}&FB&I&\texttt{1224222324}&\texttt{222243234}&W\,\texttt{4782/21430}\\
\texttt{5-127}&NFB&S&\texttt{1224222324}&\texttt{232303232}&W\,\texttt{11221/21430}\\
\texttt{5-128}&FB&I&\texttt{1224222324}&\texttt{232303234}&W\,\texttt{4783/21430}\\
\texttt{5-129}&NFB&S&\texttt{1224222324}&\texttt{232333232}&W\,\texttt{11222/21430}\\
\texttt{5-130}&FB&I&\texttt{1224222324}&\texttt{232333234}&W\,\texttt{4784/21430}\\
\texttt{5-131}&FB&I&\texttt{1224224344}&\texttt{224214444}&W\,\texttt{3479/31024}\\
\texttt{5-132}&NFB&S&\texttt{1224224344}&\texttt{224224444}&W\,\texttt{3332/32014}\\
\texttt{5-133}&FB&I&\texttt{1224224344}&\texttt{234303434}&W\,\texttt{4852/31024}\\
\texttt{5-134}&FB&I&\texttt{1224224344}&\texttt{234333434}&W\,\texttt{4805/31024}\\
\texttt{5-135}&FB&I&\texttt{1224224344}&\texttt{234333444}&W\,\texttt{4809/31024}\\
\texttt{5-136}&FB&I&\texttt{1224224344}&\texttt{234334434}&W\,\texttt{4822/31024}\\
\texttt{5-137}&FB&I&\texttt{1224224344}&\texttt{234334444}&W\,\texttt{4825/31024}\\
\texttt{5-138}&NFB&S&\texttt{1224224344}&\texttt{444444444}&W\,\texttt{11352/31024}\\
\texttt{5-139}&NFB&S&\texttt{1234222324}&\texttt{222222222}&W\,\texttt{11244/21430}\\
\texttt{5-140}&NFB&S&\texttt{1234222324}&\texttt{222222224}&W\,\texttt{5059/21430}\\
\texttt{5-141}&FB&I&\texttt{1234222324}&\texttt{222232224}&W\,\texttt{5056/21430}\\
\texttt{5-142}&NFB&S&\texttt{1234222334}&\texttt{222222222}&W\,\texttt{12508/32401}\\
\texttt{5-143}&NFB&S&\texttt{1234222334}&\texttt{222222223}&W\,\texttt{12474/32401}\\
\texttt{5-144}&NFB&S&\texttt{1234222334}&\texttt{222222224}&W\,\texttt{12477/32401}\\
\texttt{5-145}&NFB&S&\texttt{1234222334}&\texttt{222222234}&W\,\texttt{12470/32401}\\
\texttt{5-146}&NFB&S&\texttt{1234222334}&\texttt{222223224}&W\,\texttt{10991/32401}\\
\texttt{5-147}&NFB&S&\texttt{1234222334}&\texttt{222223234}&W\,\texttt{10976/32401}\\
\texttt{5-148}&NFB&S&\texttt{1234222334}&\texttt{222233233}&W\,\texttt{3333/32401}\\
\texttt{5-149}&FB&I&\texttt{1234222334}&\texttt{222233234}&W\,\texttt{3429/32401}\\
\texttt{5-150}&FB&N7&\texttt{2111222044}&\texttt{204000400}&E\,\texttt{3-001/024}\\
\texttt{5-151}&FB&D&\texttt{2111222044}&\texttt{204000404}&E\,\texttt{3-002/024}\\
\texttt{5-152}&FB&L&\texttt{2111222324}&\texttt{234330404}&E\,\texttt{4-004/0234}\\
\texttt{5-153}&FB&F&\texttt{2111222334}&\texttt{234300400}&E\,\texttt{4-005/0234}\\
\texttt{5-154}&FB&F&\texttt{2111222334}&\texttt{234330400}&E\,\texttt{4-006/0234}\\
\texttt{5-155}&FB&F&\texttt{2111222334}&\texttt{234330440}&E\,\texttt{4-007/0234}\\
\texttt{5-156}&FB&F&\texttt{2111222334}&\texttt{234334400}&E\,\texttt{4-008/0234}\\
\texttt{5-157}&FB&F&\texttt{2111222334}&\texttt{234334440}&E\,\texttt{4-009/0234}\\
\texttt{5-158}&FB&L&\texttt{2111222334}&\texttt{234334444}&E\,\texttt{4-010/0234}\\
\texttt{5-159}&FB&F&\texttt{2111222334}&\texttt{234340400}&E\,\texttt{4-011/0234}\\
\texttt{5-160}&FB&F&\texttt{2111222334}&\texttt{234344444}&E\,\texttt{4-012/0234}\\
\texttt{5-161}&FB&N7&\texttt{2111222343}&\texttt{233300300}&E\,\texttt{3-001/023}\\
\texttt{5-162}&FB&D&\texttt{2111222343}&\texttt{233333333}&E\,\texttt{3-002/023}\\
\texttt{5-163}&FB&L&\texttt{2112221343}&\texttt{233333334}&E\,\texttt{3-002/023}\\
\texttt{5-164}&FB&F&\texttt{2114224344}&\texttt{234303434}&E\,\texttt{4-013/0234}\\
\texttt{5-165}&FB&F&\texttt{2114224344}&\texttt{234333434}&E\,\texttt{4-014/0234}\\
\texttt{5-166}&FB&N6&\texttt{2114224344}&\texttt{234333444}&E\,\texttt{4-015/0234}\\
\texttt{5-167}&FB&N6&\texttt{2114224344}&\texttt{234334434}&E\,\texttt{4-016/0234}\\
\texttt{5-168}&FB&F&\texttt{2114224344}&\texttt{234334444}&E\,\texttt{4-017/0234}\\
\texttt{5-169}&FB&N6&\texttt{2133233334}&\texttt{234333432}&E\,\texttt{4-018/0234}\\
\texttt{5-170}&NFB&S&\texttt{2133233334}&\texttt{234333433}&E\,\texttt{4-019/0234}\\
\texttt{5-171}&FB&F&\texttt{2133233334}&\texttt{234334440}&E\,\texttt{4-020/0234}\\
\texttt{5-172}&FB&F&\texttt{2133233334}&\texttt{234334444}&E\,\texttt{4-021/0234}\\
\texttt{5-173}&NFB&S&\texttt{2134234334}&\texttt{234333433}&E\,\texttt{4-022/0234}\\
\texttt{5-174}&FB&F&\texttt{2134234334}&\texttt{234333434}&E\,\texttt{4-023/0234}\\
\texttt{5-175}&FB&L&\texttt{2143234212}&\texttt{222214242}&E\,\texttt{2-002/02}\\
\texttt{5-176}&FB&L&\texttt{2143234212}&\texttt{222232224}&E\,\texttt{2-002/02}\\
\texttt{5-177}&FB&L&\texttt{2143234212}&\texttt{222241213}&E\,\texttt{2-002/02}\\
\texttt{5-178}&FB&F&\texttt{2143234343}&\texttt{233333334}&E\,\texttt{3-003/023}\\
\texttt{5-179}&FB&N7&\texttt{2211222333}&\texttt{233300300}&E\,\texttt{3-001/023}\\
\texttt{5-180}&FB&V29&\texttt{2211222334}&\texttt{234300400}&E\,\texttt{4-005/0234}\\
\texttt{5-181}&FB&V29&\texttt{2211222334}&\texttt{234330400}&E\,\texttt{4-006/0234}\\
\texttt{5-182}&FB&N5&\texttt{2211222334}&\texttt{234330440}&E\,\texttt{4-007/0234}\\
\texttt{5-183}&FB&N5&\texttt{2211222334}&\texttt{234334400}&E\,\texttt{4-008/0234}\\
\texttt{5-184}&FB&V29&\texttt{2211222334}&\texttt{234334440}&E\,\texttt{4-009/0234}\\
\texttt{5-185}&FB&L&\texttt{2211222334}&\texttt{234334444}&E\,\texttt{4-010/0234}\\
\texttt{5-186}&FB&N1&\texttt{2211222334}&\texttt{234340400}&E\,\texttt{4-011/0234}\\
\texttt{5-187}&FB&V29&\texttt{2211222334}&\texttt{234344444}&E\,\texttt{4-012/0234}\\
\texttt{5-188}&FB&L&\texttt{2212222324}&\texttt{234330404}&E\,\texttt{4-004/0234}\\
\texttt{5-189}&FB&N1&\texttt{2212222342}&\texttt{232303231}&E\,\texttt{3-001/023}\\
\texttt{5-190}&FB&V29&\texttt{2212222342}&\texttt{232303232}&E\,\texttt{3-001/023}\\
\texttt{5-191}&FB&V29&\texttt{2212222342}&\texttt{232303234}&E\,\texttt{3-001/023}\\
\texttt{5-192}&FB&L&\texttt{2212222342}&\texttt{232333231}&E\,\texttt{3-002/023}\\
\texttt{5-193}&FB&L&\texttt{2212222342}&\texttt{232333232}&E\,\texttt{3-002/023}\\
\texttt{5-194}&FB&L&\texttt{2212222342}&\texttt{232333234}&E\,\texttt{3-002/023}\\
\texttt{5-195}&FB&V34&\texttt{2212222344}&\texttt{234300400}&E\,\texttt{4-005/0243}\\
\texttt{5-196}&FB&N1&\texttt{2212222344}&\texttt{234300403}&E\,\texttt{4-011/0243}\\
\texttt{5-197}&FB&V29&\texttt{2212222344}&\texttt{234300404}&E\,\texttt{4-006/0243}\\
\texttt{5-198}&FB&N5&\texttt{2212222344}&\texttt{234300434}&E\,\texttt{4-008/0243}\\
\texttt{5-199}&FB&N5&\texttt{2212222344}&\texttt{234303404}&E\,\texttt{4-007/0243}\\
\texttt{5-200}&FB&V29&\texttt{2212222344}&\texttt{234303434}&E\,\texttt{4-009/0243}\\
\texttt{5-201}&FB&V34&\texttt{2212222344}&\texttt{234333433}&E\,\texttt{4-012/0243}\\
\texttt{5-202}&FB&L&\texttt{2212222344}&\texttt{234333434}&E\,\texttt{4-010/0243}\\
\texttt{5-203}&FB&N4&\texttt{2214224344}&\texttt{234303434}&E\,\texttt{4-013/0234}\\
\texttt{5-204}&FB&B&\texttt{2214224344}&\texttt{234333434}&E\,\texttt{4-014/0234}\\
\texttt{5-205}&FB&N3&\texttt{2214224344}&\texttt{234333444}&E\,\texttt{4-015/0234}\\
\texttt{5-206}&FB&N3&\texttt{2214224344}&\texttt{234334434}&E\,\texttt{4-016/0234}\\
\texttt{5-207}&FB&B&\texttt{2214224344}&\texttt{234334444}&E\,\texttt{4-017/0234}\\
\texttt{5-208}&FB&L&\texttt{2222222222}&\texttt{222214242}&E\,\texttt{2-002/02}\\
\texttt{5-209}&FB&L&\texttt{2222222222}&\texttt{222214244}&E\,\texttt{2-002/02}\\
\texttt{5-210}&FB&L&\texttt{2222222222}&\texttt{222222222}&E\,\texttt{2-002/02}\\
\texttt{5-211}&FB&L&\texttt{2222222222}&\texttt{222222223}&E\,\texttt{2-002/02}\\
\texttt{5-212}&FB&L&\texttt{2222222222}&\texttt{222222224}&E\,\texttt{2-002/02}\\
\texttt{5-213}&FB&M&\texttt{2222222222}&\texttt{222222234}&E\,\texttt{2-002/02}\\
\texttt{5-214}&FB&M&\texttt{2222222222}&\texttt{222223224}&E\,\texttt{2-002/02}\\
\texttt{5-215}&FB&L&\texttt{2222222222}&\texttt{222223234}&E\,\texttt{2-002/02}\\
\texttt{5-216}&FB&L&\texttt{2222222222}&\texttt{222232224}&E\,\texttt{2-002/02}\\
\texttt{5-217}&FB&L&\texttt{2222222222}&\texttt{222233233}&E\,\texttt{2-002/02}\\
\texttt{5-218}&FB&L&\texttt{2222222222}&\texttt{222233234}&E\,\texttt{2-002/02}\\
\texttt{5-219}&FB&M&\texttt{2222222222}&\texttt{222233244}&E\,\texttt{2-002/02}\\
\texttt{5-220}&FB&M&\texttt{2222222222}&\texttt{222234234}&E\,\texttt{2-002/02}\\
\texttt{5-221}&FB&L&\texttt{2222222222}&\texttt{222234243}&E\,\texttt{2-002/02}\\
\texttt{5-222}&FB&L&\texttt{2222222222}&\texttt{222241213}&E\,\texttt{2-002/02}\\
\texttt{5-223}&FB&N1&\texttt{2222222224}&\texttt{224214440}&E\,\texttt{3-001/024}\\
\texttt{5-224}&FB&L&\texttt{2222222224}&\texttt{224214444}&E\,\texttt{3-002/024}\\
\texttt{5-225}&FB&V34&\texttt{2222222224}&\texttt{224224440}&E\,\texttt{3-001/024}\\
\texttt{5-226}&FB&L&\texttt{2222222224}&\texttt{224224444}&E\,\texttt{3-002/024}\\
\texttt{5-227}&FB&V34&\texttt{2222222224}&\texttt{224234440}&E\,\texttt{3-001/024}\\
\texttt{5-228}&FB&L&\texttt{2222222224}&\texttt{224234444}&E\,\texttt{3-002/024}\\
\texttt{5-229}&FB&L&\texttt{2222222324}&\texttt{234330404}&E\,\texttt{4-004/0234}\\
\texttt{5-230}&FB&L&\texttt{2222222333}&\texttt{233333333}&E\,\texttt{3-002/023}\\
\texttt{5-231}&FB&L&\texttt{2222222333}&\texttt{233333334}&E\,\texttt{3-002/023}\\
\texttt{5-232}&FB&V34&\texttt{2222222334}&\texttt{234300400}&E\,\texttt{4-005/0234}\\
\texttt{5-233}&FB&V34&\texttt{2222222334}&\texttt{234330400}&E\,\texttt{4-006/0234}\\
\texttt{5-234}&FB&N5&\texttt{2222222334}&\texttt{234330440}&E\,\texttt{4-007/0234}\\
\texttt{5-235}&FB&N5&\texttt{2222222334}&\texttt{234334400}&E\,\texttt{4-008/0234}\\
\texttt{5-236}&FB&V34&\texttt{2222222334}&\texttt{234334440}&E\,\texttt{4-009/0234}\\
\texttt{5-237}&FB&L&\texttt{2222222334}&\texttt{234334444}&E\,\texttt{4-010/0234}\\
\texttt{5-238}&FB&N1&\texttt{2222222334}&\texttt{234340400}&E\,\texttt{4-011/0234}\\
\texttt{5-239}&FB&V29&\texttt{2222222334}&\texttt{234344444}&E\,\texttt{4-012/0234}\\
\texttt{5-240}&FB&L&\texttt{2223222222}&\texttt{222222222}&E\,\texttt{2-002/02}\\
\texttt{5-241}&FB&L&\texttt{2223222222}&\texttt{222222223}&E\,\texttt{2-002/02}\\
\texttt{5-242}&FB&L&\texttt{2223222222}&\texttt{222222224}&E\,\texttt{2-002/02}\\
\texttt{5-243}&FB&L&\texttt{2223222222}&\texttt{222223231}&E\,\texttt{2-002/02}\\
\texttt{5-244}&FB&V34&\texttt{2223222234}&\texttt{224234440}&E\,\texttt{3-001/024}\\
\texttt{5-245}&FB&L&\texttt{2223222234}&\texttt{224234444}&E\,\texttt{3-002/024}\\
\texttt{5-246}&FB&N2&\texttt{2224224244}&\texttt{224214444}&E\,\texttt{3-003/024}\\
\texttt{5-247}&FB&N2&\texttt{2224224244}&\texttt{224224444}&E\,\texttt{3-003/024}\\
\texttt{5-248}&FB&B&\texttt{2224224244}&\texttt{224234444}&E\,\texttt{3-003/024}\\
\texttt{5-249}&FB&N4&\texttt{2224224344}&\texttt{234303434}&E\,\texttt{4-013/0234}\\
\texttt{5-250}&FB&B&\texttt{2224224344}&\texttt{234333434}&E\,\texttt{4-014/0234}\\
\texttt{5-251}&FB&N3&\texttt{2224224344}&\texttt{234333444}&E\,\texttt{4-015/0234}\\
\texttt{5-252}&FB&N3&\texttt{2224224344}&\texttt{234334434}&E\,\texttt{4-016/0234}\\
\texttt{5-253}&FB&B&\texttt{2224224344}&\texttt{234334444}&E\,\texttt{4-017/0234}\\
\texttt{5-254}&FB&N2&\texttt{2233233333}&\texttt{233333333}&E\,\texttt{3-003/023}\\
\texttt{5-255}&FB&B&\texttt{2233233333}&\texttt{233333334}&E\,\texttt{3-003/023}\\
\texttt{5-256}&FB&N3&\texttt{2233233334}&\texttt{234333432}&E\,\texttt{4-018/0234}\\
\texttt{5-257}&NFB&S&\texttt{2233233334}&\texttt{234333433}&E\,\texttt{4-019/0234}\\
\texttt{5-258}&FB&N4&\texttt{2233233334}&\texttt{234334440}&E\,\texttt{4-020/0234}\\
\texttt{5-259}&FB&B&\texttt{2233233334}&\texttt{234334444}&E\,\texttt{4-021/0234}\\
\texttt{5-260}&NFB&N8&\texttt{2234234333}&\texttt{233333333}&E\,\texttt{3-003/023}\\
\texttt{5-261}&NFB&S&\texttt{2234234334}&\texttt{234333433}&E\,\texttt{4-022/0234}\\
\texttt{5-262}&FB&B&\texttt{2234234334}&\texttt{234333434}&E\,\texttt{4-023/0234}\\
\texttt{5-263}&FB&F&\texttt{2311122334}&\texttt{134334440}&E\,\texttt{3-001/034}\\
\texttt{5-264}&FB&L&\texttt{2311122334}&\texttt{134334444}&E\,\texttt{3-002/034}\\
\texttt{5-265}&FB&F&\texttt{2314124344}&\texttt{134334444}&E\,\texttt{3-003/034}\\
\texttt{5-266}&FB&N7&\texttt{2321232230}&\texttt{220234040}&E\,\texttt{2-002/02}\\
\texttt{5-267}&FB&N6&\texttt{2321232234}&\texttt{224234440}&E\,\texttt{3-001/024}\\
\texttt{5-268}&FB&L&\texttt{2321232234}&\texttt{224234444}&E\,\texttt{3-002/024}\\
\texttt{5-269}&FB&L&\texttt{2322233222}&\texttt{222233231}&E\,\texttt{2-002/02}\\
\texttt{5-270}&FB&L&\texttt{2322233222}&\texttt{222233233}&E\,\texttt{2-002/02}\\
\texttt{5-271}&FB&L&\texttt{2322233222}&\texttt{222233234}&E\,\texttt{2-002/02}\\
\texttt{5-272}&FB&L&\texttt{2323232232}&\texttt{222232222}&E\,\texttt{2-002/02}\\
\texttt{5-273}&FB&L&\texttt{2323232232}&\texttt{222232224}&E\,\texttt{2-002/02}\\
\texttt{5-274}&FB&N6&\texttt{2323232234}&\texttt{224234440}&E\,\texttt{3-001/024}\\
\texttt{5-275}&FB&L&\texttt{2323232234}&\texttt{224234444}&E\,\texttt{3-002/024}\\
\texttt{5-276}&FB&N2&\texttt{2324234244}&\texttt{224234444}&E\,\texttt{3-003/024}\\
\texttt{5-277}&FB&N1&\texttt{2331332334}&\texttt{334334440}&E\,\texttt{3-001/034}\\
\texttt{5-278}&FB&L&\texttt{2331332334}&\texttt{334334444}&E\,\texttt{3-002/034}\\
\texttt{5-279}&FB&L&\texttt{2332333332}&\texttt{332333231}&E\,\texttt{2-002/03}\\
\texttt{5-280}&FB&L&\texttt{2332333332}&\texttt{332333234}&E\,\texttt{2-002/03}\\
\texttt{5-281}&FB&L&\texttt{2332333333}&\texttt{333333332}&E\,\texttt{2-002/03}\\
\texttt{5-282}&FB&L&\texttt{2332333333}&\texttt{333333333}&E\,\texttt{2-002/03}\\
\texttt{5-283}&FB&L&\texttt{2332333333}&\texttt{333333334}&E\,\texttt{2-002/03}\\
\texttt{5-284}&FB&L&\texttt{2333333332}&\texttt{332333231}&E\,\texttt{2-002/03}\\
\texttt{5-285}&FB&L&\texttt{2333333333}&\texttt{333333332}&E\,\texttt{2-002/03}\\
\texttt{5-286}&FB&L&\texttt{2333333333}&\texttt{333333333}&E\,\texttt{2-002/03}\\
\texttt{5-287}&FB&L&\texttt{2333333333}&\texttt{333333334}&E\,\texttt{2-002/03}\\
\texttt{5-288}&FB&N1&\texttt{2333333334}&\texttt{334334440}&E\,\texttt{3-001/034}\\
\texttt{5-289}&FB&L&\texttt{2333333334}&\texttt{334334444}&E\,\texttt{3-002/034}\\
\texttt{5-290}&FB&N2&\texttt{2334334344}&\texttt{334334444}&E\,\texttt{3-003/034}\\
\texttt{5-291}&FB&L&\texttt{2340401123}&\texttt{413142321}&E\,1\\
\texttt{5-292}&FB&L&\texttt{2341412234}&\texttt{424214444}&E\,\texttt{2-002/04}\\
\texttt{5-293}&FB&L&\texttt{2342423342}&\texttt{432333234}&E\,\texttt{2-002/03}\\
\texttt{5-294}&FB&L&\texttt{2343434434}&\texttt{444434444}&E\,\texttt{2-002/04}\\
\texttt{5-295}&FB&L&\texttt{2344444444}&\texttt{444444444}&E\,\texttt{2-002/04}\\

\end{longtable}\endgroup

\end{document}